\documentclass{amsart}

\usepackage{amsmath}
\usepackage[utf8]{inputenc}
\usepackage[T1]{fontenc}
\usepackage{lmodern}
\usepackage{amssymb}
\usepackage{amsthm}

\usepackage{pgfplots}
\usepackage{tikz}
\usepackage{tikz-cd}
\usepackage{placeins}

\usepackage[normalem]{ulem}

\usepackage{graphicx}
\usepackage{subcaption}
\usepackage{caption}
\usepackage{float}

\usepackage{bbm}
\usepackage{mathrsfs}
\usepackage{xcolor}
\usepackage{accents}
\usepackage{scalerel}
\usepackage{mathtools}
\usepackage{array}
\usepackage{faktor}
\usepackage{cancel}
\usepackage{mdframed}
\usepackage{stmaryrd}
\usepackage{comment}
\usepackage{cite}
\usepackage{url}
\usepackage{etoolbox}
\usepackage{enumitem}
\usepackage{needspace}

\usepackage[hidelinks]{hyperref}
\usepackage{cleveref}

\newcommand\tr{\mathrm{tr}}

\newcommand\IZ{\mathbb{Z}}

\newcommand\IQ{\mathbb{Q}}
\newcommand\IC{\mathbb{C}}

\newcommand\Wh{\mathrm{Wh}}

\newcommand\scc{\mathrm{scc}}
\newcommand\geo{\mathrm{geo}}
\newcommand\Irr{\mathrm{Irr}}

\newcommand\Mod{\mathrm{Mod}}
\newcommand\Ind{\mathrm{Ind}}
\newcommand\triv{\mathrm{triv}}
\newcommand\Span{\mathrm{Span}}
\newcommand\Stab{\mathrm{Stab}}

\newcommand\id{\mathrm{id}}
\newcommand\im{\operatorname{im}}

\newcommand\iso{\cong}

\newcommand\homot{\simeq}

\newcommand\modq{\operatorname{mod}q }

\theoremstyle{plain}

\newtheorem{theorem}{Theorem}[section]
\newtheorem{prop}[theorem]{Proposition}
\newtheorem{lemma}[theorem]{Lemma}
\newtheorem{corollary}[theorem]{Corollary}

\theoremstyle{definition}

\newtheorem{bsp}[theorem]{Example}
\newtheorem{obs}[theorem]{Observation}

\theoremstyle{definition}

\theoremstyle{definition}

\AtBeginEnvironment{proof}{%
  \setcounter{case}{0}%
  \setcounter{step}{0}%
}

\theoremstyle{plain}

\newtheorem{manualtheoreminner}{Theorem}
\newenvironment{manualtheorem}[1]{%
  \renewcommand{\themanualtheoreminner}{#1}%
  \begin{manualtheoreminner}
}{%
  \end{manualtheoreminner}
}

\newtheorem{manualpropinner}{Proposition}
\newenvironment{manualprop}[1]{%
  \renewcommand{\themanualpropinner}{#1}%
  \begin{manualpropinner}
}{%
  \end{manualpropinner}
}

\newtheorem{manualcorollaryinner}{Corollary}

\theoremstyle{definition}

\newtheorem{manualquestioninner}{Question}

\makeatletter
\@namedef{subjclassname@2020}{%
  \textup{2020} Mathematics Subject Classification}
\makeatother

\begin{document}

\title[Non-Geometric Words in Free Groups]
{Geometric Curve Homology and Non-virtually Geometric Words in Free Groups}

\author[Emre Yüksel]{Emre Yüksel}
\address{Munich, Germany}
\email{yueksel.emre@gmail.com}



\begin{abstract}
Let $V_g$ be the orientable handlebody of genus $g\ge 2$ with boundary surface $\partial V_g=\Sigma_g$. We study the first rational homology of finite handlebody covers $\widetilde V\to V_g$ and their induced boundary covers $\widetilde\Sigma\to\Sigma_g$. We show that $H_1(\widetilde V,\mathbb Q)$ is generated by lifts of geometric curves in $V_g$, that is, embedded closed curves in $V_g$ that are freely homotopic to simple closed curves on the boundary $\Sigma_g$. We also prove that $H_1(\widetilde\Sigma,\mathbb Q)$ is generated by lifts of simple closed curves on $\Sigma_g$ that are not nullhomotopic in $V_g$. Furthermore, we establish representation-theoretic
obstructions to geometricity of closed curves in $V_g$
and use these to construct non-geometric words in the
free group $F_g\cong\pi_1(V_g)$. Finally, we extend our obstructions to virtual geometricity of words in $F_g$ and give a method that allows for constructing families of non-virtually geometric words in $F_g$ for all $g\ge 2$.
\end{abstract}

\maketitle


\section{Introduction}

Let $p\colon\widetilde S\to S$ be a finite cover of a genus $g$ surface $S$, possibly with boundary. The \emph{simple closed curve homology} $H_1^{\scc}(\widetilde S,\IZ)$ is defined as the submodule of $H_1(\widetilde S,\IZ)$ that is generated by the homology classes of lifts of simple closed curves on $S$. More concretely,
$$H_1^{\scc}(\widetilde S,\IZ)=\Span_{\IZ}\left\{[\widetilde\gamma]\in H_1(\widetilde S,\IZ)\ \middle|\ \begin{array}{l}
\widetilde\gamma\text{ is a component of }p^{-1}(\gamma)\\
\text{for a simple closed curve }\gamma\subset S\end{array}\!\!\right\}.$$
In recent years, the question whether $H_1^{\scc}(\widetilde S,\IZ)=H_1(\widetilde S,\IZ)$ has been an active area of research. See, for instance, \cite{Hensel_Farb},\cite{Malestein-Putman}, \cite{Koberda_2016},\cite{Irmer}, \cite{BPS}. For finite regular covers of closed orientable surfaces with Abelian deck group, Farb and Hensel \cite[Proposition~8.4]{Hensel_Farb} showed that
$H_1^{\scc}(\widetilde S,\IC)=H_1(\widetilde S,\IC)$.
Koberda and Santharoubane \cite{Koberda_2016}
constructed finite regular covers for which
 $H_1(\widetilde S,\IZ)$
is not generated by lifts of simple closed curves,
using methods from topological quantum field theory.
Irmer \cite{Irmer} exhibited another family
of finite regular covers for which
$H_1^{\scc}(\widetilde S,\IZ)$ is a proper
submodule of $H_1(\widetilde S,\IZ)$.

For rational homology, Malestein and Putman \cite{Malestein-Putman}
constructed examples with $H_1^{\scc}(\widetilde S,\IQ)\neq H_1(\widetilde S,\IQ)$ for covers of punctured surfaces and branched covers of closed surfaces. Markovi\'c and To\v{s}i\'c \cite{Markovic} subsequently exhibited an unbranched cover of a closed surface of genus $2$ whose rational homology is not generated by lifts of simple closed curves, and Klukowski \cite{Klukowski} recently constructed such covers in every genus $g\ge 2$.

 Boggi--Putman--Salter \cite{BPS} further established that $H_1^{\scc}(\widetilde S,\IQ)$ is a symplectic subspace of $H_1(\widetilde S,\IQ)$ for finite branched covers of closed oriented surfaces. As an immediate consequence of their result, we obtain an affirmative answer for surface covers that extend
to covers of handlebodies:
\begin{prop}\label{scc-homology}
Let $p_\Sigma\colon\widetilde\Sigma\to\Sigma_g$ be a finite cover of surfaces that extends to a cover of handlebodies. Then
$$H_1^{\scc}(\widetilde\Sigma,\IQ)=H_1(\widetilde\Sigma,\IQ).$$
\end{prop}
By \cite[Theorem~A]{BPS}, this implies that finite surface covers that extend to covers of handlebodies satisfy the Putman--Wieland property: every nonzero homology class in $H_1(\widetilde\Sigma,\IQ)$ has an infinite orbit under the action induced by lifts of a suitable finite-index subgroup of the mapping class group $\Mod(\Sigma_g)$.

\subsection{The handlebody case}
For regular covers of graphs $Y\to X$,
Farb and Hensel \cite{Hensel_Farb} also asked whether
the first complex homology $H_1(Y,\IC)$ is always generated by lifts of primitive elements of the free group $\pi_1(X)$,
that is, elements that are part of a free basis.
Already in rank $2$, they constructed examples for which
$H_1^{\operatorname{prim}}(Y,\IC)\neq H_1(Y,\IC)$.

In this paper, we study the analogous situation
for covers of handlebodies and their boundary
surfaces. More precisely, let $V_g$ be the
orientable handlebody of genus $g\ge 2$,
that is, the $3$-manifold obtained by attaching $g$ $1$-handles to
a $3$-ball, and let
$p_V\colon\widetilde V\to V_g$
be a finite cover of handlebodies. Since handlebodies are homotopy equivalent to graphs,
Farb and Hensel's counterexamples already provide regular handlebody covers for which
$H_1^{\operatorname{prim}}(\widetilde V,\IC)
\neq H_1(\widetilde V,\IC)$. This suggests passing from primitive elements
to a larger class of curves that takes the
ambient surface topology into account.
Primitive elements have a natural geometric property
in the handlebody: their free homotopy classes contain
simple closed curves on the boundary surface
$\partial V_g=\Sigma_g$.

We call an embedded closed curve $c\subset V_g$
\emph{geometric} if its free homotopy class contains
a simple closed curve (s.c.c.)~on the boundary
surface $\Sigma_g$ and we define the \emph{geometric homology}
$H_1^{\geo}(\widetilde V,\IQ)$ as the subspace
of $H_1(\widetilde V,\IQ)$ that is generated by lifts
of geometric curves:
$$
H_1^{\geo}(\widetilde V,\IQ)
=\Span_{\IQ}\left\{
[\widetilde c]\in H_1(\widetilde V,\IQ)
\ \middle|\
\begin{array}{l}
\widetilde c\text{ is a component of }p_V^{-1}(c)\\
\text{for a geometric curve }c\subset V_g
\end{array}\!\!
\right\}.
$$
We will prove that the geometric homology is the entire first rational homology:
\begin{prop}\label{V-geo}
Let $p_V\colon \widetilde V\to V_g$ be a finite cover of an orientable handlebody $V_g$ of genus $g\ge 2$. Then
$$
H_1^{\geo}(\widetilde V,\IQ)
=H_1(\widetilde V,\IQ).
$$
\end{prop}
Restricting the cover $\widetilde V\to V_g$ to the
boundary induces a cover of closed surfaces
$\widetilde\Sigma\to\Sigma_g$ as in
Proposition~\ref{scc-homology}, where
$\partial\widetilde V=\widetilde\Sigma$.
This allows us to distinguish lifts of simple closed
curves on $\Sigma_g$ according to their homotopy types
in $V_g$.
In view of Proposition~\ref{V-geo}, this motivates the definition of \emph{geometric homology} of
$\widetilde\Sigma$ as
$$H_1^{\geo}(\widetilde\Sigma,\IQ)
=\Span_{\IQ}\left\{
[\widetilde\gamma]\in H_1(\widetilde\Sigma,\IQ)
\ \middle|\ \!\!\!
\begin{array}{l}
\widetilde\gamma\text{ is a component of }p_\Sigma^{-1}(\gamma) \text{ for a s.c.c. }\\
\gamma\subset\Sigma_g
\text{ that is not nullhomotopic in }V_g
\end{array}\!\!\!
\right\}.
$$
We will prove the following stronger version of Proposition~\ref{scc-homology}:
\begin{theorem}\label{main_theorem}
Let $p_\Sigma\colon \widetilde\Sigma\to\Sigma_g$ be a finite surface cover that extends to a cover of handlebodies
$p_V\colon \widetilde V\to V_g$. Then $$H_1^{\geo}(\widetilde\Sigma,\IQ)=H_1(\widetilde\Sigma,\IQ).$$
\end{theorem} 

\subsection{Geometric words in free groups}
\begin{figure}[H]
\centering
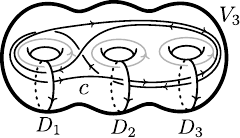
\caption{The embedded curve $c\subset V_3$ realizes the cyclically reduced word $w_c=a_1a_2a_3a_1^{-1}a_3^{-1}a_2^{-1}$ in $F_3=F\langle a_1,a_2,a_3\rangle$.}
\label{intro-curve-word}
\end{figure}

Closed curves in $V_g$ have a natural interpretation as topological realizations of words in the free group $\pi_1(V_g)$. More precisely, fix an identification 
$$\pi_1(V_g)\cong F_g=F\langle a_1,\ldots,a_g\rangle$$
such that the generators $a_i$ are dual to the meridian disks
$D_i$ of a cut system for $V_g$. For any oriented closed curve $c\subset V_g$, we may choose an embedded representative of its free homotopy class that intersects the disks $D_1,\ldots,D_g$ transversely and minimally. Recording the oriented intersections with these disks then gives a cyclically reduced word $w_c$ in the basis $X=\{a_1,\ldots,a_g\}$, where a positive or negative intersection with $D_i$ corresponds to the letter $a_i$ or $a_i^{-1}$, respectively (see Figure~\ref{intro-curve-word}).

\begin{figure}[htbp]
\centering
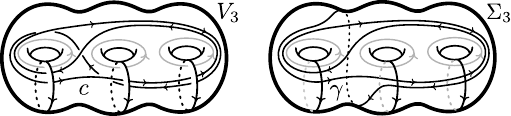
\caption{The embedded curve $c\subset V_3$ is freely homotopic to a simple closed curve $\gamma\subset \Sigma_3$.}
\label{intro-geometric-curve}
\end{figure}

Since free homotopy classes of oriented closed curves
in $V_g$ correspond naturally to conjugacy classes in $F_g$,
we may choose a cyclically reduced representative $w$
for each nontrivial conjugacy class. Such a representative is unique up to cyclic permutation. We therefore regard $w$ as a \emph{cyclic word}, that is, a cyclically reduced word with its letters indexed modulo its length. We call a cyclic word $w\in F_g$ \emph{geometric} if its associated embedded curve $c\subset V_g$ is geometric (cf.~Figure~\ref{intro-geometric-curve}).

\enlargethispage*{4\baselineskip}
Geometric words in free groups appear naturally in the study of $3$-manifolds. Gromov asked whether every one-ended hyperbolic group contains a surface subgroup \cite{Bestvina_Questions}. Gordon and Wilton \cite{Gordon-Wilton} studied this question for doubles
$D(w)=F_g*_{\langle w\rangle}F_g$
and showed that virtual geometricity of $w$ implies
the existence of a surface subgroup in one-ended doubles. A cyclic word $w\in F_g$ is called \emph{virtually geometric} if its associated embedded curve $c\subset V_g$ lifts to a geometric multicurve in some finite regular cover $\widetilde V\to V_g$. Gordon and Wilton gave examples of virtually geometric but non-geometric words and asked whether every word in a free group is virtually geometric. Manning answered this question negatively using Whitehead graphs \cite{Manning} and constructed non-virtually geometric words in $F_g$ for all $g\geq2$.

\subsection{Representation-theoretic obstructions} 
Classically, geometricity of words in free groups can be decided by first reducing a word to minimal length using Whitehead's algorithm and then applying a criterion going back to Zieschang \cite{Zieschang}, which states that a (disk-busting) word of minimal length is geometric if and only if its Whitehead graph admits an admissible planar embedding (see e.g. \cite{Manning} and Berge's program \cite{Berge}).

In this paper, we take a different direction and use
covering space theory to establish a homological
obstruction to geometricity that allows us to detect
and construct non-geometric words in $F_g$ for every
$g\ge 2$. To this end, let $\widetilde V\to V_g$ be a finite regular cover of handlebodies with
deck group $G$. Building on the representation-theoretic
methods of Farb--Hensel \cite{Hensel_Farb}
and Flamm \cite{Flamm}, we will study the complex
$G$-subrepresentations of
$H_1(\widetilde V,\IQ)\otimes_{\IQ}\IC
\iso H_1(\widetilde V,\IC)$ generated by the homology classes of lifts of geometric curves in $V_g$. Since $G$ acts transitively on the elevations of any
such curve $c$, we may choose a \emph{preferred
elevation} $\widetilde c$.
 The $\IC[G]$-subrepresentation generated by $[\widetilde c]$ is independent of this choice. Our first result in this direction is the following:

\begin{prop}[Regular representation criterion]\label{regular-orbit}
Let $p\colon\widetilde V\to V_g$ be the mod-$q$ homology cover of $V_g$ with $q\ge 2$ and let $[\widetilde c]\in H_1(\widetilde V,\IC)$ be the homology class of the preferred elevation of an embedded closed curve $c\subset V_g$. If $$\Span_{\IC[G]}\{[\widetilde c]\}\cong\IC[G],$$ then $c$ is not geometric in $V_g$. 
\end{prop}

To make this representation-theoretic obstruction explicit, we use the following description of $H_1(\widetilde V,\IC)$ as a $G$-representation due to Gaschütz (cf. \cite{GLLM}):
$$H_1(\widetilde V,\IC)\iso \IC[G]^{g-1}\oplus\IC_\triv.$$
This will allow us to explicitly construct many non-geometric words in $F_g$ for all $g\geq 2$. To extend these results to non-virtually geometric words, we use Cashen's characterization of virtual geometricity in terms of the relative JSJ decomposition of $F_g$ \cite{Cashen_Splitting}. In particular, Cashen showed that if $w$ is not a proper power and $F_g$ admits no nontrivial free or cyclic splitting relative to $w$, then virtual geometricity of $w$ implies geometricity, possibly in a non-orientable handlebody.

We introduce a notion of \emph{combinatorial rigidity}
for nonpower cyclic words $w\in F_g$ that rules out
any nontrivial free or cyclic splitting of $F_g$
relative to $w$ (see Section~\ref{ch7} and Proposition~\ref{CM-rigidity} for details).
Our final result then gives an inductive method for
modifying suitable non-virtually geometric words in
a free factor $F_k\le F_g$ to non-virtually geometric words in $F_g$ for every
finite rank $g>k$. To avoid some minor technicalities, we will choose a cyclic representative $w^\sharp$ of $w$ whose initial and terminal letters involve distinct generators. We will prove:
\begin{theorem}\label{final}
Let $w\in F_k=F\langle a_1,\ldots,a_k\rangle$ for $k\geq 2$
be a combinatorially rigid word that satisfies the regular
representation criterion for the mod-$q$ homology cover
with even $q$. Then the cyclic word
$$w_g^\dagger=w^\sharp\prod_{i=k+1}^g
a_i^{-1}[a_i^r,a_{i-1}^s]a_i\in F_g$$
is combinatorially rigid and satisfies the regular representation
criterion for all $g>k$ and all $r,s\in q\IZ_{>0}$.
In particular, $w_g^\dagger$ is not virtually geometric in $F_g$.
\end{theorem}

\needspace{2\baselineskip}
\medskip
\noindent\textbf{Organization of the paper.}
Section~\ref{ch2} introduces the basic objects and definitions. In Section~\ref{ch3} we study $H_1^{\geo}(\widetilde V,\IQ)$ and $H_1^{\geo}(\widetilde \Sigma,\IQ)$ and prove Proposition~\ref{V-geo} and Theorem~\ref{main_theorem}. In Section~\ref{ch4} we study the first complex homologies $H_1(\widetilde \Sigma,\IC)$ and $H_1(\widetilde V,\IC)$ as representations of the deck group. We recall some basic facts from covering space theory in Section~\ref{ch5} and study the lifts of geometric curves and their boundary representatives to finite regular covers, with particular attention to their homologies. In Section~\ref{ch6}, we prove Proposition~\ref{regular-orbit} which will be used to establish various representation-theoretic methods for constructing families of non-geometric words in $F_g$. Finally, in Section~\ref{ch7}, we combine our representation-theoretic obstructions to geometricity with rigidity results about free groups to construct non-virtually geometric words in every rank $g\geq 2$, proving Theorem~\ref{final}.

\medskip
\noindent\textbf{Acknowledgements.} Parts of this work were carried out while I was a Master's student at the University of Munich. I wish to thank Sebastian Hensel for many valuable discussions, comments, and suggestions. I am also especially grateful to Philipp Bader for fruitful discussions and insightful remarks on an earlier draft, which greatly improved the exposition of this paper.

\section{Definitions and Preliminaries}\label{ch2}
We begin by fixing the notation and conventions
that will be used throughout the paper and recall
some basic facts and definitions about handlebodies
and covering space theory. Throughout
Sections~\ref{ch2} and~\ref{ch3}, let
$p_V\colon\widetilde V\to V_g$ be a finite
cover of handlebodies, and let
$p_\Sigma\colon\widetilde\Sigma\to\Sigma_g$
denote its restriction to the boundary.	We will always assume all covers to be connected. Furthermore, all simple
closed curves on surfaces are always assumed to be essential, 
that is, not nullhomotopic in the surface, unless otherwise stated. Whenever the context is clear, we will
omit the subscripts from $p_V$ and $p_\Sigma$. If $d$ denotes the degree of $p_V$,
then $\widetilde V$ is a handlebody
of genus $\tilde g=1+d(g-1)$,
with boundary surface $\widetilde\Sigma$.
 
Recall that for any finite cover $p\colon\widetilde X\to X$,
we define the \emph{transfer map}
$$T_k\colon C_k(X,\IQ)\to C_k(\widetilde X,\IQ)$$
for every $k\geq 0$ by sending each singular $k$-simplex
$\sigma\colon\Delta^k\to X$ to the sum of all its lifts
to $\widetilde X$. Since $T_k$ commutes with the boundary operators, it induces a homological transfer homomorphism
$$\operatorname{tr}\colon H_k(X,\IQ)\to H_k(\widetilde X,\IQ).$$
Since $p_*\circ\operatorname{tr}=d\cdot\id$, where $d$ is the degree of the cover, the transfer map is injective. The topological setup and the corresponding maps on homology are summarized in the following commutative diagrams:

\begin{center}
\begin{tikzcd}[row sep=large, column sep=large]
\widetilde \Sigma \arrow[d, "p_\Sigma"'] \arrow[r, hook, "\iota"] 
& \widetilde V \arrow[d, "p_V"] \\
\Sigma_g \arrow[r, hook, "\iota"]                  
& V_g                 
\end{tikzcd}
\qquad
\begin{tikzcd}[row sep=large, column sep=large]
H_1(\widetilde \Sigma,\IQ)
    \arrow[d, shift left=1.2ex, "(p_\Sigma)_*", two heads]
    \arrow[r, "\iota_*", two heads]
&
H_1(\widetilde V,\IQ)
    \arrow[d, shift left=1.2ex, "(p_V)_*", two heads]
\\
H_1(\Sigma_g,\IQ)
    \arrow[u, shift left=1.2ex, "\operatorname{tr}", hook']
    \arrow[r, "\iota_*", two heads]
&
H_1(V_g,\IQ)
    \arrow[u, shift left=1.2ex, "\operatorname{tr}", hook']
\end{tikzcd}
\end{center}

An essential simple closed curve
$\delta\subseteq\Sigma_g$ is called a
\emph{meridian} if it bounds a properly
embedded disk in $V_g$.
By Dehn's lemma, this is equivalent to
$\delta$ being nullhomotopic in $V_g$
(see, e.g., \cite[Section~2]{HenselPrimer}). A collection of pairwise disjoint meridians $\delta_1,\ldots,\delta_k$ is called a \emph{system of disks} if every component of
$\Sigma_g\setminus(\delta_1\sqcup\cdots\sqcup\delta_k)$
is planar. Equivalently, if $D_1,\ldots,D_k$ are pairwise disjoint properly embedded meridian disks with $\partial D_i=\delta_i$, then cutting $V_g$ along these disks yields a disjoint union of $3$-balls. A \emph{cut system} is a system of disks consisting of $g$ meridians such that $\Sigma_g\setminus(\delta_1\sqcup\cdots\sqcup\delta_g)$ is connected, or equivalently, such that the corresponding meridian disks cut $V_g$ into a single $3$-ball.\\

Throughout, we fix oriented simple closed curves $\alpha_1,\ldots,\alpha_g,\delta_1,\ldots,\delta_g$ on $\Sigma_g$ such that $\delta_1,\ldots,\delta_g$ form a cut system for $V_g$, the curves $\alpha_i$ are pairwise disjoint, and $\alpha_i$ intersects $\delta_j$ transversely in exactly one point if $i=j$ and is disjoint from $\delta_j$ otherwise. We choose their orientations such that $i([\alpha_i],[\delta_j])=\delta_{ij}$. Here, $\delta_{ij}$ denotes the Kronecker delta. The homology classes $\{[\alpha_i],[\delta_i]\}_{i=1}^g$ thus form a symplectic basis of $H_1(\Sigma_g,\IZ)$. Under the identification $\pi_1(V_g)\cong F_g$, the curves $\alpha_i$ represent the conjugacy classes of the free generators $a_i$. The following standard lemma characterizes the kernel of the inclusion-induced map in homology.

\begin{lemma}\label{kernel}
Let $D_1,\ldots,D_g$ be the meridian disks of a cut system for $V_g$. Then the boundary curves of the disks in the preimage $p_V^{-1}(D_1\cup\cdots\cup D_g)$
form a system of disks for $\widetilde V$ and contain the meridians $\widetilde\delta_1,\ldots,\widetilde\delta_{\tilde g}$ of a cut system for $\widetilde V$. If
$\widetilde\delta_i=\partial\widetilde D_i$, then the homology classes
$\{[\widetilde\delta_1],\ldots,[\widetilde\delta_{\tilde g}]\}$
form a basis of

$$\widetilde K:=\ker\left(\iota_*\colon H_1(\widetilde\Sigma,\IQ)\to H_1(\widetilde V,\IQ)\right).$$

Furthermore, $\widetilde K$ is a Lagrangian subspace of
$H_1(\widetilde\Sigma,\IQ)$ with respect to the algebraic intersection pairing
$i(\cdot,\cdot)$.
\end{lemma}

\begin{proof}
Since cutting $V_g$ along $\mathcal D=\{D_1,\ldots,D_g\}$ yields a $3$-ball, it follows that cutting $\widetilde V$ along the preimage $p_V^{-1}(\mathcal D)$ yields a disjoint union
of $3$-balls. Removing any disk from $p_V^{-1}(\mathcal D)$ that is contained in the closure of the boundary of two distinct complementary components reduces the number of connected components by one. Repeating this until the complement is connected leaves a collection of lifted disks $\widetilde D_1,\ldots,\widetilde D_{\tilde g}$
whose complement in $\widetilde V$ is a $3$-ball. Thus they are the meridian disks of a cut system for $\widetilde V$ and their boundary curves $\widetilde\delta_1,\ldots,\widetilde\delta_{\tilde g}$ lie in the kernel of $\iota_*$. Since these curves form a cut system, their homology
classes can be completed to a standard symplectic basis $\{[\widetilde\alpha_i],[\widetilde\delta_i]\}_{i=1}^{\tilde g}$ of $H_1(\widetilde\Sigma,\IQ)$. In particular, their homology classes $[\widetilde\delta_1],\ldots,[\widetilde\delta_{\tilde g}]$ are linearly independent. Since $\iota_*$ is surjective and $\dim_{\IQ} H_1(\widetilde V,\IQ)=\tilde g$, we have
$$\dim_{\IQ}\widetilde K=2\tilde g-\tilde g=\tilde g.$$
Hence the classes $[\widetilde\delta_1],\ldots,[\widetilde\delta_{\tilde g}]$ form a basis of $\widetilde K$. Since these curves are pairwise disjoint, $\widetilde K$ is isotropic with respect to the algebraic intersection form. As $$\dim_{\IQ}\widetilde K=\tilde g=\frac12\dim_{\IQ}H_1(\widetilde\Sigma,\IQ),$$ it follows that $\widetilde K$ is Lagrangian. \end{proof}

\section{The Geometric and Simple Closed Curve Homology of Covers}\label{ch3}

Recall that $H_1^{\geo}(\widetilde V,\IQ)$ and
$H_1^{\geo}(\widetilde\Sigma,\IQ)$ denote the geometric
homologies of $\widetilde V$ and $\widetilde \Sigma$, respectively, as defined in the Introduction.
Since every non-nullhomotopic geometric curve $c$ in $V_g$ admits
a simple boundary representative on $\Sigma_g$ and free homotopies
lift to finite covers, the natural inclusion
$\iota\colon\widetilde\Sigma\hookrightarrow\widetilde V$
induces a surjection
$$\iota_*\colon H_1^{\geo}(\widetilde\Sigma,\IQ)
\to H_1^{\geo}(\widetilde V,\IQ),$$
with kernel $\widetilde K\cap H_1^{\geo}(\widetilde\Sigma,\IQ)$. We therefore have the following commutative diagram:
\begin{equation}\label{comm_diag}
	\begin{tikzcd}[row sep=large]
0 \arrow[r] & \widetilde K \arrow[r, hook] & {H_1(\widetilde\Sigma,\IQ)} \arrow[r, "\iota_*", two heads] & {H_1(\widetilde V,\IQ)} \arrow[r] & 0 \\
0 \arrow[r] & \widetilde K\cap H_1^{\geo}(\widetilde\Sigma,\IQ) \arrow[r, hook] \arrow[u, hook'] & {H_1^{\geo}(\widetilde \Sigma,\IQ)} \arrow[r, "\iota_*", two heads] \arrow[u, hook'] & {H_1^{\geo}(\widetilde V,\IQ)} \arrow[r] \arrow[u, hook'] & 0
\end{tikzcd}
\end{equation}

The following proposition is an immediate consequence of \cite[Theorem~B]{BPS}.

\begin{manualprop}{\ref{scc-homology}}
Let $p_V\colon\widetilde V\to V_g$ be a finite cover of handlebodies, and let $p_\Sigma\colon\widetilde\Sigma\to\Sigma_g$ be the induced cover of the boundary. Then
$$H_1^{\scc}(\widetilde\Sigma,\IQ)=H_1(\widetilde\Sigma,\IQ).$$
\end{manualprop}
 
\begin{proof} By \cite[Theorem~B]{BPS}, the homology $H_1^{\scc}(\widetilde \Sigma,\IQ)$ is a symplectic subspace of $H_1(\widetilde\Sigma,\IQ)$.  Since $\widetilde K\subseteq H_1^{\scc}(\widetilde\Sigma,\IQ)$ is Lagrangian in $H_1(\widetilde\Sigma,\IQ)$ with respect to the algebraic intersection form, it follows that $\widetilde K$ is also Lagrangian in $H_1^{\scc}(\widetilde\Sigma,\IQ)$. Consequently, $$2\cdot \dim_{\IQ}\widetilde K=\dim_{\IQ}H_1^{\scc}(\widetilde\Sigma,\IQ).$$
Since $\dim_{\IQ}\widetilde K=\tilde g$, that implies
$$\dim_{\IQ}H_1^{\scc}(\widetilde\Sigma,\IQ)=2\tilde g=\dim_{\IQ}H_1(\widetilde\Sigma,\IQ)$$ which proves the assertion.	
\end{proof}
Throughout, we will call any component of $p_\Sigma^{-1}(\gamma)$ an \emph{elevation} of $\gamma$ and we use the same terminology for components of $p^{-1}_V(c)$ for embedded closed curves $c$ in $V_g$. Using Proposition~\ref{scc-homology}, we are now ready to prove: 

\begin{manualprop}{\ref{V-geo}}
Let $p_V\colon \widetilde V\to V_g$ be a finite cover of handlebodies. Then
$$H_1^{\geo}(\widetilde V,\IQ)=H_1(\widetilde V,\IQ).$$
\end{manualprop}

\begin{proof}Since $H_1^{\geo}(\widetilde V,\IQ)\subseteq H_1(\widetilde V,\IQ)$ holds by definition, it suffices to show the converse inclusion. By Proposition~\ref{scc-homology} and the surjectivity of $\iota_*$, it follows that $H_1^{\scc}(\widetilde\Sigma,\IQ)$ surjects onto $H_1(\widetilde V,\IQ)$. The proof of Proposition~\ref{V-geo} therefore reduces to showing that $\iota_*H_1^{\scc}(\widetilde \Sigma,\IQ)\subseteq H_1^{\geo}(\widetilde V,\IQ).$ To this end, let 
 $\gamma\subset\Sigma_g$ be any simple closed curve  and let $\widetilde\gamma$ be an elevation of $\gamma$. If $\gamma$ is freely homotopic to some embedded closed curve $c\subset V_g$ that is not nullhomotopic in $V_g$, then by the homotopy lifting property, $\widetilde \gamma$ is freely homotopic to an elevation $\widetilde c$ of $c$ such that
$$\iota_*[\widetilde\gamma]=[\widetilde c]\in H_1^{\geo}(\widetilde V,\IQ).$$ 
Otherwise, if $\gamma$ is nullhomotopic in $V_g$, then for every elevation $\widetilde\gamma$ of $\gamma$ we have
$$\iota_*[\widetilde\gamma]=0\in H_1^{\geo}(\widetilde V,\IQ).$$
This shows the claim. 
\end{proof}

Some of the homological information on
$\widetilde\Sigma$ is lost when passing to the homology
of $\widetilde V$.
In particular, the homology classes of elevations
of meridians vanish in $H_1(\widetilde V,\IQ)$.
These classes may nevertheless be expressed as linear
combinations of homology classes of elevations of
curves that are not meridians.
It is therefore natural to ask whether
$H_1(\widetilde\Sigma,\IQ)$ is already generated by
elevations of simple closed curves on $\Sigma_g$
that are not nullhomotopic in $V_g$.
Theorem~\ref{main_theorem} shows that this is indeed
the case.

\begin{manualtheorem}{\ref{main_theorem}}
Let $p_\Sigma\colon\widetilde\Sigma\to\Sigma_g$
be a finite surface cover that
extends to a cover of handlebodies
$p_V\colon\widetilde V\to V_g$.
Then
$$
H_1^{\geo}(\widetilde\Sigma,\IQ)
=H_1(\widetilde\Sigma,\IQ).
$$
\end{manualtheorem}

\begin{proof}
Observe that by Proposition~\ref{V-geo} and the short five lemma
applied to \eqref{comm_diag}, it suffices to show that
$\widetilde K\subseteq H_1^{\geo}(\widetilde\Sigma,\IQ)$.
Our strategy is to show that every generator $[\widetilde\delta_i]$ of $\widetilde K$ lies in $H_1^{\geo}(\widetilde\Sigma,\IQ)$. Recall that by Lemma~\ref{kernel}, each $\widetilde\delta_i$ is the lift of some meridian $\delta_j\subset \Sigma_g$. It therefore suffices to fix $j\in \{1,...,g\}$ and to consider an arbitrary lift $\widetilde\delta$ of $\delta_j$. To this end, let $\widetilde\alpha_{j1},\ldots,
\widetilde\alpha_{jn}$ be the elevations
of $\alpha_j$, each of which elevates with respective degrees
$r_1,\ldots,r_n$, and put
$$
R=\operatorname{lcm}(r_1,\ldots,r_n).
$$
Let $T_{\alpha_j}$ denote the Dehn twist about $\alpha_j$ and let $T^R_{\alpha_j}$ denote the $R$th power of $T_{\alpha_j}$. Then $T_{\alpha_j}^R(\delta_j)$ is a simple closed
curve that is freely homotopic to $a_j^{\pm R}$ in $V_g$
and is therefore not nullhomotopic in $V_g$.
\begin{figure}[!hb]
\centering
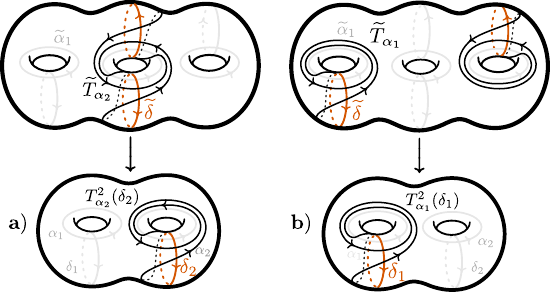
\caption{Figures $\mathbf{a)}$ and $\mathbf{b)}$ illustrate
the lifts of $T^2_{\alpha_2}(\delta_2)$ and
$T^2_{\alpha_1}(\delta_1)$, respectively, in the
$\IZ/2\IZ$-cover $\widetilde\Sigma\to \Sigma_2$ obtained by counting algebraic
intersection with $\delta_2$ modulo $2$.}
\label{dehn_lift}
\end{figure} 
\FloatBarrier
\noindent
The power $T_{\alpha_j}^R$ lifts to
the multitwist (see e.g. \cite[§2.2]{BPS})
$$
\widetilde T_\alpha
=
\prod_{k=1}^n
T_{\tilde\alpha_{jk}}^{R/r_k}
$$
about all elevations of $\alpha_j$.
Since $\delta_j$ bounds a disk in $V_g$,
it lifts with degree $1$.
Hence, there exists exactly one index
$\ell\in\{1,\ldots,n\}$ such that
$\widetilde\alpha_{j\ell}$ intersects
$\widetilde\delta$ exactly once,
while all other elevations of $\alpha_j$
are disjoint from $\widetilde\delta$
(cf.~Figure~\ref{dehn_lift}).
Using the standard formula for the
action of a Dehn twist
$$
(\widetilde T_\alpha)_*([\widetilde\delta])
=
[\widetilde\delta]
+
\sum_{k=1}^n
\frac{R}{r_k}
i([\widetilde\delta],
[\widetilde\alpha_{jk}])
[\widetilde\alpha_{jk}],
$$
we obtain
$$
(\widetilde T_\alpha)_*([\widetilde\delta])
-
\frac{R}{r_\ell}
i([\widetilde\delta],[\widetilde\alpha_{j\ell}])
[\widetilde\alpha_{j\ell}]
=
[\widetilde\delta].
$$
Since $\widetilde T_\alpha(\widetilde\delta)$
is an elevation of $T_{\alpha_j}^R(\delta_j)$,
both terms on the left-hand side
belong to
$H_1^{\geo}(\widetilde\Sigma,\IQ)$.
Since $\widetilde\delta$ was chosen arbitrarily,
the claim follows.\end{proof}

\section{The Representation Theory of the Deck Group}\label{ch4}

From this point onward, we restrict to the class of finite regular covers and  follow the convention of
\cite{Hensel_Farb} and consider all homology groups
with complex coefficients unless otherwise specified. 
Let us denote by $K\leq\pi_1(V_g)$ the normal subgroup
that corresponds to the regular cover
$p_V\colon\widetilde V\to V_g$ with deck group $G$.
The induced boundary cover
$p_\Sigma\colon\widetilde\Sigma\to\Sigma_g$
then corresponds to
$j_*^{-1}(K)\leq\pi_1(\Sigma_g)$,
where $j_*$ denotes the map induced on
fundamental groups by the inclusion
$j\colon\Sigma_g\hookrightarrow V_g$.
Since $j_*$ is surjective, we have
$$
\pi_1(\Sigma_g)/j_*^{-1}(K)
\iso \pi_1(V_g)/K\iso G.
$$
Hence the induced surface cover has the same
deck group $G$. The actions of $G$ on
$\widetilde V$ and $\widetilde\Sigma$ induce
corresponding actions on their first homology
groups, endowing both $H_1(\widetilde V,\IC)$
and $H_1(\widetilde\Sigma,\IC)$ with the
structure of $G$-representations.

A useful starting point for studying
$H_1(\widetilde V,\IC)$ as a $G$-representation
is the natural direct sum decomposition
of $\IC[G]$-modules provided by the transfer
(see, e.g., \cite[Lemma~2.3]{Flamm}):
\begin{equation}\label{ker+tr}
H_1(\widetilde V,\IC)
=
\ker(p_V)_*\oplus\im\tr.
\end{equation}
Here, the image of the transfer is precisely the
$G$-invariant subspace of $H_1(\widetilde V,\IC)$,
while $\ker(p_V)_*$ is the direct sum of all
nontrivial isotypic components.

To describe $H_1(\widetilde V,\IC)$ as a $G$-representation,
we recall the following theorem of Gaschütz
(cf.~\cite{GLLM}), which we already mentioned
briefly in the Introduction:
\begin{theorem}[Gaschütz]\label{Gaschuetz}
Let $p\colon\widetilde V\to V_g$ be a finite
regular cover of handlebodies with deck group $G$.
Then there is an isomorphism of $\IC[G]$-modules
$$
H_1(\widetilde V,\IC)
\iso
\IC[G]^{g-1}\oplus\IC_{\triv},
$$
where $\IC[G]$ and $\IC_{\triv}$ denote
the regular and trivial $G$-representations,
respectively.
\end{theorem}

In the surface case, the analogous
description is provided by the following Chevalley--Weil
formula \cite{CW}, which fully characterizes
$H_1(\widetilde\Sigma,\IC)$ as a
$\IC[G]$-module (see also \cite{Hensel_Farb}
for background):

\begin{theorem}[Chevalley--Weil]\label{CW}
Let $\widetilde\Sigma\to\Sigma_g$ be a finite
regular cover of surfaces
with deck group $G$. Then there is an
isomorphism of $\IC[G]$-modules
$$
H_1(\widetilde\Sigma,\IC)
\iso
\IC[G]^{2(g-1)}\oplus\IC_{\triv}^2.
$$
\end{theorem}
The $G$-equivariance of the induced map
$$\iota_*\colon H_1(\widetilde\Sigma,\IC)\to H_1(\widetilde V,\IC)$$
establishes that $\widetilde K=\ker\iota_*$
is a subrepresentation of
$H_1(\widetilde\Sigma,\IC)$. By the formulas of Chevalley--Weil and Gaschütz
we have the following commutative diagram (also compare \cite{Hensel} for related considerations):

\begin{center}
\begin{tikzcd}[row sep=large, column sep=large]
0 \arrow[r] &
\widetilde K \arrow[r, hook] \arrow[d,"="] &
H_1(\widetilde\Sigma,\IC)
\arrow[r, "\iota_*", two heads] \arrow[d, "\iso"] &
H_1(\widetilde V,\IC)
\arrow[r] \arrow[d, "\iso"] &
0 \\
0 \arrow[r] &
\widetilde K \arrow[r, hook] &
\IC[G]^{2(g-1)}\oplus\IC^2_{\triv}
\arrow[r, two heads] &
\IC[G]^{g-1}\oplus\IC_{\triv}
\arrow[r] &
0
\end{tikzcd}
\end{center}
By the semisimplicity of finite
$G$-representations, this short exact sequence
splits. Comparing the two decompositions,
we consequently obtain a description of $\widetilde K$ as a $\IC[G]$-module:
$$
\widetilde K
\iso
\IC[G]^{g-1}\oplus\IC_{\triv}.
$$

Recall that for any simple closed curve $\gamma\subset\Sigma_g$, an \emph{elevation} of $\gamma$ is a connected component of $p_\Sigma^{-1}(\gamma)$. For a non-simple closed curve $\gamma$, elevations are
understood as closed lifts of the smallest positive
power of $\gamma$ that admits a closed lift.  Since the deck group $G$ acts transitively on the elevations of $\gamma$, we may fix one such elevation $\widetilde\gamma$ and call it the \emph{preferred elevation}. If $\gamma$ lifts with degree $1$, we also refer to $\widetilde\gamma$ as the \emph{preferred lift}. We use the same terminology for embedded closed curves $c\subset V_g$ and their elevations to $\widetilde V$.  Let $\phi_\Sigma\colon\pi_1(\Sigma_g)\to G$ be the defining epimorphism of $p_\Sigma\colon\widetilde\Sigma\to\Sigma_g$. We denote by $G_\gamma:=\Stab_G(\widetilde\gamma)$ the stabilizer of the simple closed curve $\widetilde\gamma$ with respect to the $G$-action. If $\gamma$ elevates with degree $k$, then $G_\gamma$ is a cyclic subgroup of order $k$, generated by $\phi_\Sigma(\gamma)\in G$ for a suitable based representative of $\gamma$. In particular, the $G$-orbit of the preferred elevation $\widetilde\gamma$ has cardinality $n=[G:G_\gamma]$ and the $n$ elevations $\widetilde\gamma_1,\ldots,\widetilde\gamma_n$ are indexed by the left cosets $gG_\gamma\in G/G_\gamma$.\\

Let $\widetilde\gamma$ denote the preferred elevation of $\gamma$. Then we denote by
$$W_\gamma:=\Span_{\IC}\{g\cdot[\widetilde\gamma]\mid g\in G\}=\Span_{\IC[G]}\{[\widetilde\gamma]\}\subseteq H_1^{\scc}(\widetilde\Sigma,\IC)$$
the $\IC$-linear subspace generated by the $G$-orbit of the homology
class of the preferred elevation of $\gamma$. Let $R_1,\ldots,R_m$ be the connected components of
$$\widetilde\Sigma\setminus p_\Sigma^{-1}(\gamma)
=\widetilde\Sigma\setminus
\left(\widetilde\gamma_1\sqcup\cdots\sqcup
\widetilde\gamma_n\right).$$
Note that the elevations of $\gamma$ are pairwise nonisotopic,
since every connected component of
$\widetilde\Sigma\setminus p_\Sigma^{-1}(\gamma)$
covers a component of $\Sigma_g\setminus\gamma$
and therefore has negative Euler characteristic.
Farb and Hensel established in \cite[Lemma~8.6]{Hensel_Farb}
that $W_\gamma$ then fits into an exact sequence,
where the maps are induced by the natural identifications
of multicurves in the various direct sums:
\begin{equation}\label{exc1}
0
\longrightarrow
\IC\left[\sum_{j=1}^m\partial R_j\right]
\longrightarrow
\bigoplus_{j=1}^m\IC[\partial R_j]
\longrightarrow
\bigoplus_{i=1}^n\IC[\widetilde\gamma_i]
\longrightarrow
W_\gamma
\longrightarrow
0.
\end{equation}

To describe $W_\gamma$ as a $G$-representation,
we identify the individual terms of the exact
sequence~\eqref{exc1} as $\IC[G]$-modules. To this end, observe that the $G$-action permutes the subsurfaces $R_1,\ldots,R_m$ and preserves their orientations. Hence the formal sum $\sum_{j=1}^m\partial R_j$ is $G$-invariant, and therefore
$$\IC\left[\sum_{j=1}^m\partial R_j\right]\iso\IC_{\triv}.$$
As previously mentioned, the $G$-action on the elevations of $\gamma$ identifies this $G$-set with $G/G_\gamma$. Thus by the standard description of induced representations we have
$$\bigoplus_{i=1}^n\IC[\widetilde\gamma_i]\iso\Ind_{G_\gamma}^G\IC_{\triv}.$$
For each $R_j$, let $K_j=\Stab_G(R_j)$. After relabelling, let $R_1,\ldots,R_s$ represent the distinct $G$-orbits of the complementary components. Finally, we have
$$\bigoplus_{j=1}^m\IC[R_j]\iso\bigoplus_{j=1}^s\Ind_{K_j}^G\IC_{\triv}.$$
We can therefore express (\ref{exc1}) as an exact
sequence of $\IC[G]$-modules:
\begin{equation}\label{exact}
0\to \IC_{\triv} \xrightarrow{\phi_1}\bigoplus_{j=1}^s\Ind_{K_j}^G\IC_{\triv} \xrightarrow{\phi_2} \Ind_{G_\gamma}^G\IC_{\triv} \xrightarrow{\phi_3} W_\gamma \to 0.
\end{equation}
From this we immediately obtain the following

\begin{prop}\label{dim}
Let $p\colon\widetilde\Sigma\to\Sigma_g$ be a finite regular cover of
a closed surface and let $\gamma\subset\Sigma_g$ be a simple closed
curve. Let $n=[G:G_\gamma]$
be the number of elevations of $\gamma$, and let
$r=\#\pi_0\left(\widetilde\Sigma\setminus p^{-1}(\gamma)\right)$ be the number of connected components of $\widetilde\Sigma\setminus p^{-1}(\gamma)$. Then
$$\dim_\IC W_\gamma=n-r+1.$$
\end{prop}

\begin{proof}
By the exact sequence (\ref{exact}) we have \begin{align*}
\dim_{\IC}W_\gamma
&=
\dim_{\IC}\Ind_{G_\gamma}^G\IC_{\triv}
-
\left(
\sum_{j=1}^s
\dim_{\IC}\Ind_{K_j}^G\IC_{\triv}
-
\dim_{\IC}\IC_{\triv}
\right)
\\
&=
[G:G_\gamma]
-
\sum_{j=1}^s[G:K_j]
+
1 \end{align*}
For each orbit representative $R_j$, the index $[G:K_j]$
is the number of complementary components contained in the $G$-orbit
of $R_j$. Hence
$$
\sum_{j=1}^s[G:K_j] =\#\pi_0\left(\widetilde\Sigma\setminus p^{-1}(\gamma)\right).
$$
This shows the claim.
\end{proof}

If $\gamma$ is a simple boundary representative   
of a geometric curve  $c\subset V_g$, we now consider the $\IC[G]$-submodule that is generated by the (homology classes of the) elevations of $c$:$$
Z_c:=\iota_*(W_\gamma)=\Span_{\IC[G]}\{\iota_*[\widetilde\gamma]\}=\Span_{\IC[G]}\{[\widetilde c]\}\subseteq H_1(\widetilde V,\IC)
$$
Restricting $\iota_*$ to $W_\gamma$ then gives the following commutative
diagram
\begin{center}
\begin{tikzcd}[row sep=large, column sep=large]
0 \arrow[r] &
\widetilde K \arrow[r, hook] &
H_1(\widetilde\Sigma,\IC)
\arrow[r, two heads, "\iota_*"] &
H_1(\widetilde V,\IC) \arrow[r] &
0
\\
0 \arrow[r] &
\widetilde K\cap W_\gamma
\arrow[r, hook] \arrow[u, hook'] &
W_\gamma
\arrow[r, two heads, "\iota_*"] \arrow[u, hook'] &
Z_c
\arrow[r] \arrow[u, hook'] &
0
\end{tikzcd}
\end{center}

and by the $G$-equivariance of $\iota_*$, we therefore have an isomorphism of $\IC[G]$-modules
\begin{equation}\label{Z-quotient}
Z_c\iso W_\gamma/\left(\widetilde K\cap W_\gamma\right).
\end{equation}
Thus, passing from $W_\gamma$ to $Z_c$ introduces additional linear relations among the classes
$[\widetilde\gamma_1],\ldots,[\widetilde\gamma_n]$
if and only if $\widetilde K\cap W_\gamma\not=0$. In particular, we have
$$\dim_{\IC}Z_c\le\dim_{\IC}W_\gamma.$$
This inequality can be strict, as the following example illustrates.
\begin{bsp}\label{nontrivial}
Consider the two-sheeted regular cover $p_V\colon\widetilde V\to V_2$ defined by the epimorphism $\varphi\colon\pi_1(V_2)\to\IZ/2\IZ$, with $\varphi(a_1)=\varphi(a_2)=1$. Topologically, this cover is obtained by cutting $V_2$ along both meridian disks $D_1,D_2$, which yields a $3$-ball $B'$ with $4$ marked boundary disks, and then identifying two copies of $B'$ along their boundary disks pairwise by orientation-reversing homeomorphisms according to their markings.\\

Now consider the power $T_{\alpha_2}^{2}$ of the Dehn twist about $\alpha_2$. Since the image $\gamma=T_{\alpha_2}^2(\delta_2)$ is (up to orientation) freely homotopic to the curve $c\subset V_2$ that represents the element $a_2^2\in F_2$, it follows that $\gamma$ lifts with degree $1$ to two distinct simple closed curves $\widetilde\gamma_1,\widetilde\gamma_2$ on $\widetilde\Sigma$.
By Proposition~\ref{dim}, we have $$\dim_\IC W_\gamma = 2-r+1.$$ Here, $r$ denotes the number of connected components of $\widetilde\Sigma\setminus p_{\Sigma}^{-1}(\gamma)$. Since $\alpha_1$ is disjoint from $\gamma$, and $\varphi(a_1)=1$, it follows that $\varphi\circ j_*$ maps $\pi_1(\Sigma_2\setminus\gamma)$ surjectively onto $\IZ/2\IZ$. Thus $\widetilde\Sigma\setminus p_\Sigma^{-1}(\gamma)$ is connected and we have $\dim_\IC W_\gamma=2$ (compare Observation~\ref{components}). In particular, the classes
$[\widetilde\gamma_1]$ and $[\widetilde\gamma_2]$
are linearly independent in $H_1(\widetilde\Sigma,\IC)$. Since $\alpha_2$ elevates with degree $2$, it admits a single elevation $\widetilde\alpha_2$ on $\widetilde\Sigma$. Since both $\widetilde\gamma_1$ and $\widetilde\gamma_2$ are freely homotopic to $\widetilde\alpha_2$ in $\widetilde V$, we may choose orientations such that
$$
\iota_*[\widetilde\gamma_1]
=\iota_*[\widetilde\gamma_2]
=\iota_*[\widetilde\alpha_2]\neq0,
$$
where the last inequality follows from
$(p_V)_*\iota_*[\widetilde\alpha_2]=2[a_2]\neq0$.
\end{bsp}

The two elevations $\widetilde\gamma_1,\widetilde\gamma_2$ of $\gamma$ represent linearly independent homology classes in $H_1(\widetilde\Sigma,\IC)$
 and are permuted by the nontrivial deck transformation in $\IZ/2\IZ$. Thus 
$$W_\gamma\iso\IC_\triv\oplus\IC_{\operatorname{sgn}}.$$
In the handlebody $\widetilde V$, however, both elevations are freely homotopic to the same elevation of $\alpha_2$. Their homology classes therefore coincide, so the entire deck group $\IZ/2\IZ$ acts trivially on $Z_c$. Consequently,
$$Z_c\iso\IC_\triv,\qquad
\widetilde K\cap W_\gamma\iso\IC_{\operatorname{sgn}}.$$

The dimension formula in Proposition~\ref{dim} particularly implies that whenever the multicurve of elevations $p_\Sigma^{-1}(\gamma)$ separates the cover $\widetilde\Sigma$ or whenever $\gamma$ does not lift with degree $1$ to $\widetilde\Sigma$, neither $W_\gamma$ nor $Z_c$ can be isomorphic to the regular representation $\IC[G]$. We summarize this in the following lemma:
\begin{samepage}
\begin{lemma}\label{orbit}
Let $p_V\colon\widetilde V\to V_g$ be a finite regular cover of
handlebodies with deck group $G$, and let
$p_\Sigma\colon\widetilde\Sigma\to\Sigma_g$
be the induced cover of the boundary.
Let $c\subset V_g$ be a geometric curve with simple boundary
representative $\gamma\subset\Sigma_g$.
If $\gamma$ does not lift with degree $1$, or if
$p_\Sigma^{-1}(\gamma)$ separates $\widetilde\Sigma$, then
$$
\dim_{\IC}Z_c\le\dim_{\IC}W_\gamma<|G|.
$$
\end{lemma}
\end{samepage}

We emphasize that the condition that $p_\Sigma^{-1}(\gamma)$ separates $\widetilde\Sigma$ does not require the individual elevations $\widetilde\gamma_i$ to be separating; a separating simple closed curve on $\Sigma_g$ may have nonseparating elevations in $\widetilde\Sigma$.

\section{Lifting Closed Curves to Covers}\label{ch5}

In this section, we use the preceding results to
establish an obstruction to geometricity in terms
of mod-$q$ homology covers. 

To this end, recall that for any surface cover
$p\colon\widetilde S\to S$, the preimage of a separating
simple closed curve is always separating.
For nonseparating curves, we use the following
elementary observation from covering space theory.

\begin{obs}\label{components}
Let $p\colon\widetilde S\to S$ be a finite regular cover of surfaces with deck group $G$ and defining epimorphism $\phi\colon\pi_1(S)\to G.$
Let $\gamma\subset S$ be a nonseparating simple closed curve and let
$$j_*\colon \pi_1(S\setminus\gamma)\to \pi_1(S)$$ be the $\pi_1$-induced map of the inclusion $j\colon S\setminus\gamma\hookrightarrow S$. Then
$$\#\pi_0\left(\widetilde S\setminus p^{-1}(\gamma)\right)=\left[G:\im(\phi\circ j_*)\right].$$
\end{obs}

A rich family of covers for which this separation property
is easily verified even for nonseparating curves is provided
by the boundary covers induced by mod-$q$ homology covers
of handlebodies. The latter are finite characteristic
Abelian covers with particularly useful representation-theoretic
properties, allowing us to translate the geometric obstruction
from Lemma~\ref{orbit} into an explicit condition on elements
of the free group $F_g$.
\subsection{Modulo $q$ homology covers} The mod-$q$ homology cover for $q\ge 2$ is the finite regular Abelian cover $p_V\colon \widetilde V\to V_g$
that is defined by the composition of the abelianization
$\pi_1(V_g)\to H_1(V_g,\IZ)$
with reduction modulo $q$
$$\Phi\colon \pi_1(V_g)\xrightarrow{\operatorname{ab}} H_1(V_g,\IZ)\xrightarrow{\modq} H_1(V_g,\IZ/q\IZ)\iso(\IZ/q\IZ)^g.$$
Restricting the cover to the boundary $\partial V_g=\Sigma_g$ induces a surface
cover $p_\Sigma\colon\widetilde\Sigma\to\Sigma_g$
with the same deck group
$G\iso H_1(V_g,\IZ/q\IZ)$ and its defining epimorphism factors through $\Phi$ via
$$\Psi\colon\pi_1(\Sigma_g)\to\pi_1(V_g)\xrightarrow{\Phi}H_1(V_g,\IZ/q\IZ).$$ 

\begin{figure}[htbp]
\centering
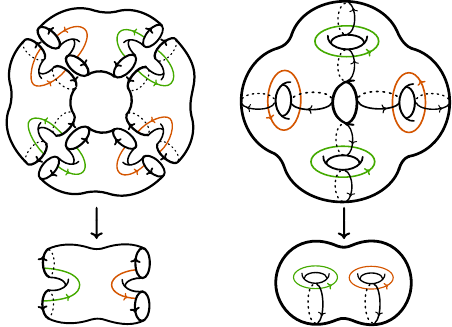
\caption{The boundary surface cover $\widetilde\Sigma\to \Sigma_2$ that is induced by the mod-$2$ homology cover $\widetilde V\to V_2$ by restricting to the boundary.}
\label{fun_domain}
\end{figure}
Topologically, the induced mod-$q$ boundary cover $\widetilde\Sigma\to\Sigma_g$ is constructed as follows. Cutting $\Sigma_g$ along the cut system $\delta_1,\ldots,\delta_g$ yields a sphere $S_{2g}$ with $2g$ boundary components. We take $q^g$ copies of $S_{2g}$, indexed by $G=(\IZ/q\IZ)^g$, and identify the corresponding boundary components according to the standard generators of $G$, as illustrated in Figure~\ref{fun_domain}. \\

We now combine Proposition~\ref{dim} with Observation~\ref{components} to prove the following lemma.
\begin{lemma}\label{mod-q}
Let $\widetilde \Sigma\to \Sigma_g$ be the boundary cover with deck group $G$ that is induced by the mod-$q$ homology handlebody cover. Let $\gamma$ be a closed curve on $\Sigma_g$ and let $\widetilde\gamma$ be the preferred elevation of $\gamma$. If $$\Span_{\IC[G]}\{[\widetilde\gamma]\}\iso \IC[G],$$ then $\gamma$ is not freely homotopic to a simple closed curve.
\end{lemma}
For the proof of Lemma~\ref{mod-q} it suffices to
consider the case where $\gamma$ lifts with degree $d=1$,
since otherwise $\gamma$ has fewer than $|G|$ elevations
and hence
$$
\dim_{\IC}\Span_{\IC[G]}\{[\widetilde\gamma]\}<|G|.
$$
\begin{proof}[Proof of Lemma~\ref{mod-q}]
Suppose that $\gamma$ is freely homotopic to a simple
closed curve. Since free homotopies lift to covers,
we may assume without loss of generality that $\gamma$
itself is simple. If $\gamma$ is separating, then $\widetilde\Sigma\setminus p^{-1}_\Sigma(\gamma)$ is a disjoint union of connected components, each of which is a cover of one of the connected components of $\Sigma_g\setminus \gamma$ and thus $\dim_{\IC}W_\gamma<\vert G\vert$. Therefore, suppose that $\gamma$ is nonseparating. Since we assume that $\gamma$ lifts with degree $1$, we have $\gamma\in \ker\Psi$. Its homology class $[\gamma]$ therefore lies in the kernel
$$K_q=\ker\left(H_1(\Sigma_g,\IZ/q\IZ)\xrightarrow{\iota_*} H_1(V_g,\IZ/q\IZ)\right).$$
By the surjectivity of
$\iota_*\colon H_1(\Sigma_g,\IZ/q\IZ)
\to H_1(V_g,\IZ/q\IZ)$,
for every $x\in H_1(V_g,\IZ/q\IZ)$ we may choose
$\widehat x\in H_1(\Sigma_g,\IZ/q\IZ)$ with
$\iota_*(\widehat x)=x$. Since $K_q$ is totally isotropic with respect to the algebraic intersection form on $H_1(\Sigma_g,\IZ/q\IZ)$, it follows that the algebraic intersection of elements in $H_1(\Sigma_g,\IZ)$ with $[\gamma]$ modulo $q$ descends to a well-defined map
\begin{align*}
	\theta\colon H_1(V_g,\IZ/q\IZ)\to \IZ/q\IZ,\quad x\mapsto i(\widehat x,[\gamma]).
\end{align*}
Since $\gamma$ is nonseparating, there exists a simple closed curve $\beta\subseteq\Sigma_g$ that intersects $\gamma$ exactly once and we have
 $i([\beta],[\gamma])=\pm 1$. Thus, the map $\theta$ is nonzero and the kernel is therefore a proper subgroup $\ker \theta< H_1(V_g,\IZ/q\IZ)$. Now let
$$j_*\colon \pi_1(\Sigma_g\setminus\gamma)\to\pi_1(\Sigma_g)$$
be the $\pi_1$-induced map of the inclusion $j\colon \Sigma_g\setminus\gamma\hookrightarrow \Sigma_g$. For every closed curve $\eta$ contained in $\Sigma_g\setminus\gamma$ we have $i([\eta],[\gamma])=0$. Hence, $\theta$ vanishes on $\Psi(j_*\pi_1(\Sigma_g\setminus\gamma))$, and thus $\im(\Psi\circ j_*)\le\ker\theta$. Since $\ker\theta<H_1(V_g,\IZ/q\IZ)$, it follows by Observation~\ref{components} together with
Proposition~\ref{dim} that $\dim_{\IC}W_\gamma<|G|$,
contradicting our assumption.
\end{proof}

\subsection{Non-orientable handlebodies}\label{non-orientable}
For even $q$, Lemma~\ref{mod-q} also holds for
the mod-$q$ homology cover
$p_H\colon\widetilde H\to H_g$ of a non-orientable
handlebody $H_g$. Indeed, this cover factors through
the mod-$2$ homology cover $\widehat H\to H_g$. Since the orientation character
$\omega_H\colon\pi_1(H_g)\to\IZ/2\IZ$ factors through
$H_1(H_g,\IZ/2\IZ)$, it follows that both $\widehat H$
and $\widetilde H$ are orientable. The kernel
$$K_2=\ker\left(H_1(\partial H_g,\IZ/2\IZ)
\to H_1(H_g,\IZ/2\IZ)\right)$$
is generated by the homology classes of meridians of a cut
system and is therefore totally isotropic with respect to
the mod-$2$ intersection pairing, denoted $i(\cdot,\cdot)_2$.
If a simple closed curve $\gamma\subset\partial H_g$ lifts
with degree $1$ to $\partial\widetilde H$, then it also
lifts with degree $1$ to $\partial\widehat H$. Thus
$[\gamma]\in K_2$ and therefore $i([\gamma],[\gamma])_2=0$,
so $\gamma$ is two-sided. The proof of Lemma~\ref{mod-q}
then establishes that the complement of the preimage of
$\gamma$ in $\partial\widehat H$ is disconnected,
and hence the complement of the preimage of $\gamma$
in $\partial\widetilde H$ is disconnected as well.
Since $\partial\widetilde H$ is connected, there exists
an elevation of $\gamma$ whose two sides lie in distinct
connected components of the complement. The oriented
boundary of either of these components therefore gives
a nontrivial relation among the homology classes of the
$|G|$ elevations of $\gamma$. Hence
$$\dim_{\IC}W_\gamma<|G|.$$
Thus the conclusion of Lemma~\ref{mod-q} also applies to
non-orientable handlebodies for even $q$. We will pick up
the discussion about non-orientable handlebodies again
in Section~\ref{ch7}.

\section{Constructing Non-Geometric Words in Free Groups}\label{ch6}

In this section, we use the representation theory of the deck group to develop several explicit constructions of non-geometric words in $F_g$. A key ingredient is the following proposition from the
Introduction, which is an immediate consequence of
Lemma~\ref{orbit} and Lemma~\ref{mod-q}.

\begin{manualprop}{\ref{regular-orbit}}[Regular representation criterion]
Let $p\colon\widetilde V\to V_g$ be the mod-$q$ homology cover of $V_g$ with $q\ge 2$ and let $[\widetilde c]\in H_1(\widetilde V,\IC)$ be the homology class of the preferred elevation of an embedded closed curve $c\subset V_g$. If $$\Span_{\IC[G]}\{[\widetilde c]\}\cong\IC[G],$$ then $c$ is not geometric in $V_g$.  \end{manualprop}

The problem of explicitly constructing non-geometric words in $F_g$ can therefore be reduced to finding closed curves in the mod-$q$ homology cover $\widetilde V\to V_g$ whose homology classes generate a copy of the regular representation under the action of the deck group. An effective way to do this is to use a deformation retraction of the handlebody $V_g$ onto the
$g$-petalled rose $R_g$, that is, the $g$-fold wedge sum of the circle $S^1$ with basepoint $*$. This deformation retraction $V_g\homot R_g$ lifts to a $G$-equivariant deformation retraction $\widetilde V\homot\Gamma_q$, where $\Gamma_q\to R_g$ is the corresponding graph cover. Since $H_1(\widetilde V,\IC)$ and $H_1(\Gamma_q,\IC)$ are naturally isomorphic as $G$-representations, it suffices to find an edge loop in $\Gamma_q$ whose $G$-orbit in homology spans a copy of $\IC[G]$. To this end, we fix a free basis $X=\{a_1,...,a_g\}$ of $F_g=F\langle X\rangle$. The images $\phi(a_1),\ldots,\phi(a_g)$ of the generators of $F_g$ under the defining epimorphism $$\phi\colon F_g\to H_1(F_g,\IZ/q\IZ)\cong(\IZ/q\IZ)^g,
$$  form a basis of $G=(\IZ/q\IZ)^g$ and $\Gamma_q$ is the Cayley graph $\operatorname{Cay}(G,\phi(X))$. The vertices of $\Gamma_q$ are thus identified with the elements of $G$, with the preferred lift $\widetilde *$ of the basepoint $*$ of $R_g$ corresponding
to $1_G\in G$. We identify each oriented (closed) edge of $R_g$ with a generator $a_i\in F_g$ and denote by $\widetilde a_1,...,\widetilde a_g$ the preferred lifts of $a_1,...,a_g$ starting at the preferred vertex $1_G$. Each edge in $\Gamma_q$ is a $G$-translate of one of the preferred lifts $\widetilde a_1,...,\widetilde a_g$ and we have the following natural identifications  (compare e.g. \cite[Section 2.1]{GLLM} and \cite[Section 1.2]{Harlander}):\begin{align*}
C_1^{\operatorname{cell}}(\Gamma_q,\IZ)\iso \bigoplus_{i=1}^g \IZ[G]\cdot\widetilde a_i,\qquad C_0^{\operatorname{cell}}(\Gamma_q,\IZ)\iso \IZ[G]\cdot\widetilde *,
\end{align*} where $C_1^{\operatorname{cell}}(\Gamma_q,\IZ)$ and
$C_0^{\operatorname{cell}}(\Gamma_q,\IZ)$ denote the
cellular chain groups in degrees $1$ and $0$, respectively.
The absence of $2$-cells in $\Gamma_q$ implies that $$H_1(\Gamma_q,\IZ)=\ker \left(C_1^{\operatorname{cell}}(\Gamma_q,\IZ)\xrightarrow{\partial^{\operatorname{cell}}}C_0^{\operatorname{cell}}(\Gamma_q,\IZ)\right)$$ and we will often identify an edge loop in $\Gamma_q$ with its
associated cellular $1$-cycle. Conversely, since $\Gamma_q$
is connected, every integral $1$-cycle can be represented
by an edge loop based at the preferred vertex.
Following the notation in \cite{Hensel_Farb}, we denote by $$\Irr(G):=\{V_0=\IC_\triv, V_1,...,V_r\}$$ the set of isomorphism classes of irreducible complex $G$-representations. The formula of Gaschütz (Theorem~\ref{Gaschuetz}) for any finite regular handlebody cover $\widetilde V$ can thus be restated as 
\begin{equation}\label{neu_gaschuetz}
H_1(\widetilde V,\IC) \iso \left(\bigoplus_{V_i\in \Irr(G)} V_i^{(g-1)\dim V_i}\right)\oplus \IC_\triv.\end{equation}
Since the deck group $G$ for the mod-$q$ homology cover $\Gamma_q\to R_g$ is Abelian, every $V_i\in\Irr(G)$ is $1$-dimensional and the regular representation decomposes into a direct sum of all irreducible representations $\IC[G]\iso\bigoplus_{V_i\in\Irr(G)}V_i.$ In particular, by \eqref{neu_gaschuetz} and the
$G$-equivariant homotopy equivalence
$\widetilde V\homot\Gamma_q$, we have \begin{equation}H_1(\Gamma_q,\IC) \iso \left(\bigoplus_{V_i\in \Irr(G)} V_i^{(g-1)}\right)\oplus \IC_\triv.\end{equation} 

Hence, in order to find a homology class
$[z]\in H_1(\Gamma_q,\IZ)\subseteq H_1(\Gamma_q,\IC)$
whose $G$-orbit spans a copy of $\IC[G]$, it is enough to
construct $[z]$ with a nonzero contribution from every
$V_i\in\operatorname{Irr}(G)$. Then we have
$$\operatorname{Span}_{\IC[G]}\{[z]\}\cong\IC[G]$$
and Proposition~\ref{regular-orbit} implies that the projected edge loop
in $R_g$ cannot realize a geometric word in
$F_g\cong\pi_1(R_g)$.

\subsection{An explicit construction in rank two}\label{ch6.1} 
\begin{figure}[!htbp]
\centering
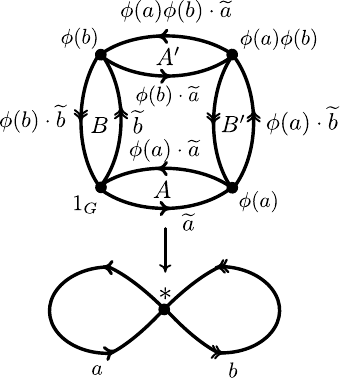
\caption{The mod-$2$ homology cover of graphs $\Gamma_2\to R_2$.}
\label{ng-figure}
\end{figure}

We carry out this construction for the mod-$2$ homology cover in the simplest case $F_2=F\langle a,b\rangle$. We emphasize that neither the resulting edge paths nor the words in $F_2$ constructed below are unique (compare \cite[Section~3]{HenselMove} for a similar construction in a different context). To begin with, let $\widetilde a$ and $\widetilde b$ denote the preferred lifts of the edges $a$ and $b$, respectively. Thus, $\widetilde a$ is the oriented edge joining $1_G$ to $\phi(a)$ and $\widetilde b$ the oriented edge joining $1_G$ to $\phi(b)$ (cf. Figure~\ref{ng-figure}).

\begin{figure}[htbp]
\centering
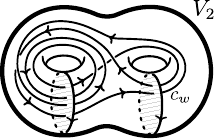
\caption{The curve $c_w\subset V_2$ that realizes the word $w=a^3b^{-1}ab$ in $F_2$ is not freely homotopic to a simple closed curve on the boundary surface $\Sigma_2$.}
\label{ng-ex}
\end{figure}

By the identification (\ref{neu_gaschuetz}) we have the following direct sum decomposition into irreducible representations 
$$H_1(\Gamma_2,\IC)\iso V_a\oplus V_b\oplus V_{ab}\oplus \IC_\triv^2$$

 where $V_a,V_b,V_{ab}\in \Irr(G)$ are the three nontrivial ($1$-dimensional) irreducible representations of $G$ that correspond to the characters $(1,-1),(-1,1)$ and $(-1,-1)$, respectively. The corresponding characters $\rho_V\colon G\to\IC^\times$
for $V\in\Irr(G)$ are determined by their values on
the generators $\phi(a),\phi(b)$ of $G$. In $V_a$, the deck transformation $\phi(a)$ acts with eigenvalue $+1$ and $\phi(b)$ with eigenvalue $-1$. Let $A$ denote the preferred elevation of $a$, that is, the edge loop $\widetilde a+\phi(a)\widetilde a$ based at the preferred vertex $1_G$, and similarly for $B=\widetilde b+\phi(b)\widetilde b$. Let $A'=\phi(b)A$ and $B'=\phi(a) B$ be the vertical and horizontal reflections of $A$ and $B$, respectively. Since $\phi(a)$ fixes $A-A'$ while $\phi(b)$ acts on $A-A'$ with eigenvalue $-1$, the irreducible representation $V_a$ is generated by $A-A'$ and we write $$V_a=\langle A-A'\rangle.$$ Similarly, $$V_b=\langle B-B'\rangle.$$ For $V_{ab}$ and the character $(-1,-1)$, consider the lift of $(ab)^2$, i.e. the edge loop based at the preferred vertex $1_G$: $$C=\widetilde a+\phi(a)\widetilde b+\phi(a)\phi(b)\widetilde a+\phi(b)\widetilde b$$ and let $C'$ be the lift of $(ba)^2$, i.e. the edge loop given by $$C'=\widetilde b+\phi(b)\widetilde a+\phi(a)\phi(b)\widetilde b+\phi(a)\widetilde a.$$ The deck transformations $\phi(a)$ and $\phi(b)$ interchange $C$ and $C'$ and for $V_{ab}$ we can therefore take$$V_{ab}=\langle C-C'\rangle.$$ Now recall that by the direct sum decomposition \eqref{ker+tr} the image of the
transfer is precisely the trivial isotypic
component $\IC_\triv^2$. By the injectivity of the transfer, any nonzero class in $H_1(R_2,\IC)$ therefore
yields a nonzero contribution to this component. We may choose, for instance, $\tr([a])=A+A'\neq 0$.
Combining this transfer class with the three
nontrivial irreducible contributions, we obtain
the edge loop based at the preferred vertex $1_G$:
$$
\begin{aligned}
z
&=\frac{1}{2}\bigl((A-A')+(B-B')+(C-C')\bigr)
+\tr([a])\\
&=2\widetilde a+\phi(a)\widetilde a
+\phi(a)\phi(b)\widetilde a
+\phi(b)\widetilde b
-\phi(a)\phi(b)\widetilde b,
\end{aligned}
$$
which projects to an edge loop in $R_2$
that represents the word $w=a^3b^{-1}ab$.
By construction we obtain
$$\Span_{\IC[G]}\{[z]\}\iso\IC[G],$$
and thus $w$ is not geometric in $F_2$.
The embedded closed curve that realizes $w$ in the genus $2$
handlebody $V_2$ is illustrated in Figure~\ref{ng-ex}.
\subsection{Non-geometric words in free factors} While the choice of $g=2$ in the preceding example was made for the sake of simplicity, the construction is not restricted to rank $2$. Identifying $F_2=\langle a_1,a_2\rangle$ with a free factor of $F_g$, we will see that the regular representation criterion continues to detect the non-geometricity of $w\in F_g$ for every $g\geq 3$. To make this precise, let $p\colon\Gamma\to R_g$ be any finite regular cover of graphs with defining epimorphism $\phi\colon\pi_1(R_g)\to G$ and a fixed identification
$$\pi_1(R_g)\cong F\langle a_1,\ldots,a_g\rangle.$$
For $1\leq k\leq g$, consider the subgraph $R_k\subseteq R_g$ whose oriented edges are labelled by $a_1,\ldots,a_k$, and let $\Gamma_H$ denote the connected component of $p^{-1}(R_k)$ containing the preferred vertex. The restriction of $p$ to $\Gamma_H$ yields a regular cover of $R_k$ with deck group
$$H=\phi(F_k)=\langle\phi(a_1),\ldots,\phi(a_k)\rangle\leq G.$$
The following lemma is motivated by the proof of \cite[Proposition~1.2]{Flamm}. We include a short proof for completeness.
\begin{lemma}\label{induction-lemma}
For every $v\in H_1(\Gamma_H,\IC)$, there is
an isomorphism of $G$-representations
$$
\Span_{\IC[G]}\{v\}
\iso
\operatorname{Ind}_H^G
\left(\Span_{\IC[H]}\{v\}\right).
$$
In particular, if
$\Span_{\IC[H]}\{v\}\iso\IC[H]$, then
$\Span_{\IC[G]}\{v\}\iso\IC[G]$.
\end{lemma}

\begin{proof}
The connected components of $p^{-1}(R_k)$ are
precisely the $G$-translates of $\Gamma_H$, indexed
by the cosets $G/H$. Since these components
are pairwise disjoint subgraphs of $\Gamma$, their
inclusions induce an injection on first homology (cf. \cite[Claim 2.4]{HenselMove}).
Consequently, the span of the $G$-orbit of $v$
decomposes as the direct sum of the translates
of the span of its $H$-orbit, giving
$$\Span_{\IC[G]}\{v\}\iso\operatorname{Ind}_H^G\left(\Span_{\IC[H]}\{v\}\right).$$
The second assertion follows from
$\operatorname{Ind}_H^G\IC[H]\iso\IC[G]$.
\end{proof}
\begin{corollary}\label{free_factor}
	Let $F_k\le F_g$ be a free factor for $2\le k\le g$ and let $w\in F_k$ be a cyclic word whose associated curve $c\subset V_k$ satisfies the regular representation criterion (Proposition~\ref{regular-orbit}) in the mod-$q$ homology cover with $q\ge2$. Then $w$ is not geometric in $F_g$. \end{corollary}
Topologically, Corollary~\ref{free_factor} shows that the
obstruction to geometricity of closed curves in
handlebodies provided by the regular representation
criterion is preserved by handle attachments.
\subsection{Primitive commutators}
Recall that an element of $F_g$ is called \emph{primitive} if it can be extended to a basis. For any regular cover with Abelian deck group $G$, any commutator lifts with degree $1$. In this setting, \cite[Proposition 1.2]{Flamm} establishes that for an elevation $\widetilde{[a_1,a_2]}$ of the primitive commutator $[a_1,a_2]=a_1a_2a_1^{-1}a_2^{-1}$ there is an isomorphism of $G$-representations
\begin{align}\label{xenia}
	\Span_{\IC[G]}\{[\widetilde{[a_1,a_2]}]\}\iso \IC[G]/\Ind_H^G\IC_\triv
\end{align}
with subgroup $H=\langle\phi(a_1),\phi(a_2)\rangle\leq G$. In rank $g=2$, we have $H=G$ and the isomorphism (\ref{xenia}) simplifies to
$$\Span_{\IC[G]}\{[\widetilde{[a_1,a_2]}]\}\iso \IC[G]/\IC_\triv.$$
Together with Proposition~\ref{regular-orbit}, this implies
that adding a suitable nonzero (integral) transfer class to the preferred
lift of a primitive commutator in $F_2$ yields a homology class
that can be realized by an edge loop in $\Gamma_q$ which projects
to an edge loop in $R_2$ that can not be represented by a geometric word in $F_2$.
\begin{bsp}\label{flamm}
Let $c=[a_1,a_2]$ be the primitive commutator and let $\widetilde c$ denote its preferred lift to $\Gamma_2$. To obtain a nonzero contribution to the trivial isotypic component, we add the transfer class $\tr([a_1])=[A]+[A']$. Since the preferred lift $\widetilde c$ passes through the basepoints of both elevations $A,A'$, we can insert the corresponding closed paths into $\widetilde c$. This yields an edge loop in the cover $\Gamma_2$ whose projection to $R_2$ is labelled by
$$a_1^2a_1a_2a_1^{-1}a_1^2a_2^{-1}=a_1^3a_2a_1a_2^{-1}.$$
Consequently,
$$[\widetilde c]+\tr([a_1])=[\widetilde w],$$
where $\widetilde w$ is the preferred lift of $w=a_1^3a_2a_1a_2^{-1}$.
Since the addition of $\tr([a_1])$ does not affect the nontrivial irreducible components, we have
$$\Span_{\IC[G]}\{[\widetilde w]\}\iso\IC[G],$$
and $w$ is therefore not geometric in $F_2$. 
\end{bsp}

\subsection{Free differential calculus}
In light of the preceding discussion, it is natural to ask if
one can read off from a given word $w\in F_g$ whether it satisfies
the regular representation criterion, without having to keep
track of edge paths and their translates in the cover. For this purpose, we recall some basic facts about Fox derivatives. Most of the following observations are standard and for background we refer to \cite{Fox}, \cite[Section~3]{Lyndon} and
\cite[Section~5.15]{Magnus}. See also \cite[Section~3.1]{GL} and \cite{Harlander} for similar treatments.

Recall that for each generator $a_i$ of $F_g$ there exists a unique map $$\frac{\partial}{\partial a_i}\colon F_g \to \IZ[F_g]$$ called the \emph{Fox derivative}, defined by the rules \begin{equation}
	\frac{\partial a_j}{\partial a_i}=\delta_{ij},\qquad \frac{\partial w_1w_2}{\partial a_i}=\frac{\partial w_1}{\partial a_i}+w_1\frac{\partial w_2}{\partial a_i}
\end{equation} for $i,j=1,...,g$ and $w_1,w_2\in F_g$. Here, $\IZ[F_g]$ denotes the integral group ring of $F_g$ and $\delta_{ij}$ denotes the Kronecker delta. The defining epimorphism $\phi\colon F_g\to G$
extends by linearity to a surjective ring homomorphism
$$\phi\colon\IZ[F_g]\to\IZ[G].$$ Under the identification of
$C_1^{\operatorname{cell}}(\Gamma_q,\IZ)$ with
$\bigoplus_{i=1}^g\IZ[G]\widetilde a_i$, the product
rule for Fox derivatives implies that for any word
$w\in\ker\phi$, the preferred lift $\widetilde w$
represents the homology class
\begin{equation}\label{fox-deriv}
[\widetilde w]
=\sum_{i=1}^g
\phi\left(\frac{\partial w}{\partial a_i}\right)
\widetilde a_i.
\end{equation}
Since $G$ is Abelian, for every $V\in\Irr(G)$
the character $\rho_V\colon G\to\IC^\times$
extends by linearity to a $\IC$-algebra homomorphism
$$\rho_V\colon\IC[G]\to\IC.$$
The following lemma now establishes a purely algebraic criterion
for non-geometricity of words in the kernel of the defining epimorphism of the mod-$q$ homology cover.
\begin{lemma}\label{fox-lemma}
Let $G=(\IZ/q\IZ)^g$ for $q,g\geq2$ and let
$\phi\colon F_g\to G$ be an epimorphism. Let $w\in\ker\phi$.
If
$$\left(
\rho_V\left(\phi\left(\frac{\partial w}{\partial a_1}\right)\right),
\ldots,
\rho_V\left(\phi\left(\frac{\partial w}{\partial a_g}\right)\right)
\right)\not=0$$
for every $V\in\Irr(G)$, then $w$ is not geometric.
\end{lemma}
\begin{proof}
Let $z$ denote the preferred lift of $w$ to $\Gamma_q$.
Then $\Span_{\IC[G]}\{[z]\}\iso\IC[G]$ if and only if
the image $P_V([z])$ under the projection $$P_V\colon H_1(\Gamma_q,\IC)\to H_1(\Gamma_q,\IC)_V,\ v\mapsto \frac{1}{\vert G\vert}\sum_{h\in G}\rho_V(h^{-1})h\cdot v$$ onto the $V$-isotypic component $H_1(\Gamma_q,\IC)_V$ is nonzero for every $V\in \Irr(G)$. We denote by $$e_V:= \frac{1}{\vert G\vert}\sum_{h\in G}\rho_V(h^{-1})h$$ the central idempotent in $\IC[G]$. Since $e_Vh=\rho_V(h)e_V$ for all $h\in G$,
we obtain by linearity that
$e_Vf=\rho_V(f)e_V$ for every $f\in\IC[G]$. By \eqref{fox-deriv}, we thus have \begin{equation*}
P_V([z])=\sum_{i=1}^g
\rho_V\left(\phi\left(\frac{\partial w}{\partial a_i}\right)\right)
e_V\widetilde a_i.
\end{equation*}Since the $e_V\widetilde a_i$ are linearly independent in $C_1^{\operatorname{cell}}(\Gamma_q,\IC)$,
the claim follows.
\end{proof}
\begin{bsp}
	Consider the word $w=aba^2b^2\in F_2$. Then $w$
	is contained in the kernel of any epimorphism
	$\phi\colon F_2\to(\IZ/3\IZ)^2.$
	We have
	$$\phi\left(\frac{\partial w}{\partial a}\right)
	=1+\phi(a)\phi(b)+\phi(a)^2\phi(b),\quad \phi\left(\frac{\partial w}{\partial b}\right)
	=\phi(a)+\phi(b)+\phi(b)^2.$$
	If $\rho_V(\phi(b))=1$, then
	$$\rho_V\left(\phi\left(\frac{\partial w}{\partial b}\right)\right)
	=\rho_V(\phi(a))+2\not=0.$$
Otherwise, we have $\rho_V(\phi(b))=e^{\pm 2\pi i/3}$ and hence
$$\rho_V(\phi(b))+\rho_V(\phi(b))^2=-1.$$
It thus follows that
$$\rho_V\left(\phi\left(\frac{\partial w}{\partial b}\right)\right)
=\rho_V(\phi(a))-1,$$
which is zero precisely when $\rho_V(\phi(a))=1$.
	In this case, however,
	$$\rho_V\left(\phi\left(\frac{\partial w}{\partial a}\right)\right)
	=1+2\rho_V(\phi(b))\not=0.$$
	Thus, by the preceding lemma, $w=aba^2b^2$ is not geometric in $F_2$.
\end{bsp}

\section{Non-Virtually Geometric Words in Free Groups}\label{ch7}
\enlargethispage*{\baselineskip}
The regular representation criterion in \Cref{regular-orbit} does not rule out virtual geometricity; non-geometric words in $F_g$  may become geometric after passing to finite-index subgroups. Indeed, the non-geometric words considered in
Section~\ref{ch6.1} and Example~\ref{flamm} are
Baumslag--Solitar words and hence virtually geometric
by \cite[Theorem~21]{Gordon-Wilton}.\\

The goal of this final section is to modify the
non-geometric words constructed in the preceding
section so as to obstruct virtual geometricity.
In \cite[Theorem~5.12]{Cashen_Splitting}, Cashen
established a characterization of virtual geometricity
in terms of the relative JSJ decomposition of a free
group. We will use this characterization below and
first recall the necessary terminology and definitions
(see also \cite{Cashen_Macura}).

\subsection{Free and cyclic splittings} Recall that a \emph{splitting of $F_g$} is a graph-of-groups decomposition of $F_g$, or equivalently an action of $F_g$ on the associated Bass--Serre tree. A splitting is called \emph{free} if all edge groups are trivial, and \emph{cyclic} if all edge groups are cyclic. We call a splitting \emph{nontrivial} if the action of $F_g$ on its Bass--Serre tree has no global fixed vertex. A splitting of $F_g$ is said to be \emph{relative to $w$} if the cyclic subgroup generated by $w$ is elliptic in the corresponding Bass--Serre tree, that is, if $w$ is conjugate into a vertex group (cf. \cite[Definition~4.1]{Cashen_Manning}). Unless stated otherwise, all free and cyclic
splittings are understood to be nontrivial.\\

Throughout the remaining discussion, we fix a free
basis $X=\{a_1,\ldots,a_g\}$ of $F_g$ and denote by
$\mathcal T=\operatorname{Cay}(F_g,X)$ the associated
Cayley tree. We write $\overline{\mathcal T}=\mathcal T\cup\partial\mathcal T$ for its compactification by the Gromov boundary. A \emph{line} in $\mathcal T$ is the image of an isometric embedding $\mathbb R\hookrightarrow\mathcal T$. We assume that $w$ is cyclically reduced. Following Cashen--Macura \cite{Cashen_Macura}, for $h\in F_g$ the \emph{$w$-line at $h$} is the unique bi-infinite geodesic in $\mathcal T$ containing all vertices $hw^m$ for $m\in\IZ$. Writing $\ell_w$ for the line at the identity, the \emph{line pattern} generated by $w$ is the collection $\mathcal L_w=\{h\ell_w\mid h\in F_g\}$ of distinct $F_g$-translates of $\ell_w$.\\

By \cite[Corollary~5.6]{Cashen_Splitting}, virtual geometricity implies geometricity for rigid multiclasses, with the caveat that the geometric realization may be in a non-orientable handlebody. Here, \emph{rigidity} means that the decomposition space $\mathcal D$ of $\partial \mathcal T$ associated to the cyclic word $w$ is connected and admits neither cut points nor cut pairs (see \cite[Def.~ 1.2]{Cashen_Splitting} and \cite[Section 1A]{Cashen_Splitting}).  Moreover, since we restrict to singleton multiclasses, the exceptional case of a three-holed sphere in \cite[Theorem~4.18]{Cashen_Splitting} can never occur. Thus, if $w$ is not a proper power and $F_g$ admits no nontrivial free or cyclic splitting relative to $w$, it suffices to rule out geometric realizations of $w$ in both orientable and non-orientable handlebodies to establish non-virtual geometricity. This suggests a strategy for turning non-geometric words into non-virtually geometric ones: starting with a cyclic word $w\in F_g$ that satisfies the regular representation criterion for a mod-$q$ homology cover with even $q\ge 2$, we modify $w$ suitably to rule out any nontrivial free or cyclic splitting relative to the resulting word, while preserving the representation-theoretic obstruction to geometricity. The choice of even $q$ allows us to rule out geometric realizations in non-orientable handlebodies (compare Section~\ref{non-orientable}), which is essential for our application of \cite[Corollary~5.6]{Cashen_Splitting}. These modifications will be carried out using
generalized Whitehead graphs.

\subsection{Generalized Whitehead graphs}
Recall that any cyclically reduced word $w\in F_g$
has an associated classical Whitehead graph $\Wh(w)$
with vertex set $X^\pm=X\cup X^{-1}$. In our convention, each occurrence
	of a cyclic subword $xy$ in $w$ determines an edge joining
	$x$ to $y^{-1}$. Cashen and Macura use the equivalent
	convention with an edge joining $x^{-1}$ to $y$
	(cf. \cite[Section~3.1]{Cashen_Macura}); the two
	conventions differ only by inversion of vertex labels.

More generally, let $A\subseteq\overline{\mathcal T}$ be a connected subset containing all of its limit points in
	$\partial\mathcal T$. The \emph{Whitehead graph over $A$},
	denoted by $\Wh(A)$, has one vertex for each connected
	component of $\overline{\mathcal T}\setminus A$.
Two distinct vertices are joined by an edge for each
line $\ell\in\mathcal L_w$ whose endpoints in
$\partial\mathcal T$ lie in the corresponding
complementary components
\cite[Definition~4.2]{Cashen_Macura}. Since $F_g$ acts transitively on the vertices of
	$\mathcal T$ and preserves the line pattern $\mathcal L_w$,
	the graphs $\Wh(\{v\})$ are isomorphic for all
	vertices $v\in\mathcal T$.
	If $w$ is not a proper power, each of these graphs
	is isomorphic to $\Wh(w)$, up to inversion of
	vertex labels.
	We refer to Whitehead graphs over general subsets $A$
	as \emph{generalized Whitehead graphs}. For a line
	$\gamma\subseteq\mathcal T$, we write $\Wh(\gamma)$
	for the Whitehead graph over $\gamma\cup\partial\gamma$,
	where $\partial\gamma\subseteq\partial\mathcal T$. We write $w^\infty$ for the bi-infinite word obtained
by repeating $w$ in both directions.\\

The following proposition gives a criterion for ruling
out relative free and cyclic splittings of $F_g$. 
\begin{prop}\label{CM-rigidity}
Let $w\in F_g$ be a cyclically reduced word that is not a proper power. If $w$ satisfies the following
connectivity and matching conditions:
\begin{enumerate}
    \item[\textbf{(C)}] $\Wh(w)$ is $3$-connected.
    \item[\textbf{(M)}] For every $x\in X^\pm$, there exist letters $s_i,t_i\in X^\pm$, $i=1,2,3$, such that the reduced three-letter words $s_i^{-1}xt_i$ occur in $w^\infty$ up to inversion, where the $s_i$ are pairwise distinct and the $t_i$ are pairwise distinct,
\end{enumerate}
then $F_g$ admits no nontrivial free or cyclic splitting relative to $w$. 
\end{prop}

By Whitehead's results \cite{diskbusting}, condition~$(C)$
rules out free splittings of $F_g$ relative to $w$.
In other words, $w$ is \emph{diskbusting}, meaning
that it is not conjugate into any proper free factor
of $F_g$. The proof of Proposition~\ref{CM-rigidity} is an adaptation of \cite[Proposition~5.4]{Cashen_Manning}, replacing their fullness assumption by the weaker conditions~$(C)$ and~$(M)$.

\begin{proof}[Proof of Proposition~\ref{CM-rigidity}]
Since condition~$(C)$ rules out relative free splittings, it remains to exclude any relative cyclic splittings of $F_g$. By \cite[Lemma~4.3]{Cashen_Manning}, it suffices to show that $\Wh(\gamma)$ is connected for every line $\gamma\subseteq\mathcal T$. To this end, consider any line $\gamma$ and parametrize it with unit speed so that $\gamma(n)$ is a vertex of $\mathcal T$ for every $n\in\IZ$. Let $x_n\in X^\pm$ denote the label of the oriented edge from $\gamma(n)$ to $\gamma(n+1)$. For integers $p\leq q$, put $K=\gamma([p,q])$. Let $C^-$ and $C^+$ be the components of $\overline{\mathcal T}\setminus K$ containing the negative and positive rays of $\gamma\setminus K$, respectively. Let $W(K)$ be the full subgraph of $\Wh(K)$ obtained by deleting the vertices corresponding to $C^-$ and $C^+$. The vertices of $W(K)$ can be identified with pairs $(n,s)$, where
$$p\leq n\leq q,\qquad s\notin\{x_{n-1}^{-1},x_n\}.$$
For each $p\leq n\leq q$, let $W_n$ be the full
	subgraph of $W(K)$ spanned by the vertices $(n,s)$.
	Recall that we have an identification $\Wh(\{\gamma(n)\})\cong\Wh(w)$, up to inversion of vertex labels.
	Since $W_n$ is obtained by deleting the two
	vertices corresponding to the directions of
	$\gamma$ at $\gamma(n)$, it is connected
	by condition~$(C)$. Moreover, for each $p\leq n<q$, condition~$(M)$ provides three reduced subwords
	$$s_i^{-1}x_nt_i,\qquad i=1,2,3,$$ occurring in $w^\infty$ up to inversion, with pairwise distinct $s_i$ and pairwise
	distinct $t_i$. Reducedness gives $s_i\neq x_n$ and
	$t_i\neq x_n^{-1}$, while pairwise distinctness excludes at most one index at each endpoint. Hence, for some $i$, we have
	$$s_i\neq x_{n-1}^{-1},\qquad t_i\neq x_{n+1}.$$
	The corresponding line in $\mathcal L_w$ therefore determines an edge joining
	$(n,s_i)\in W_n$ to $(n+1,t_i)\in W_{n+1}$ which implies that $W(K)$ is connected. As $K$ increases along the line $\gamma$, the corresponding graphs $W(K)$ form an increasing family of full subgraphs of $\Wh(\gamma)$, exhausting all its vertices and edges. Hence the graph
	$$\Wh(\gamma)=\varinjlim_{K\subseteq\gamma}W(K)$$
	is connected, thus ruling out relative cyclic splittings. This finishes the proof.
\end{proof}
We call a cyclic word $w\in F_g$
\emph{combinatorially rigid} if it is not a proper
power and satisfies conditions \textup{$(C)$} and
\textup{$(M)$} of Proposition~\ref{CM-rigidity}. Combining Proposition~\ref{CM-rigidity} with \cite[Corollary~5.6]{Cashen_Splitting}, we obtain:

\begin{corollary}\label{CM-NVG}
Let $w\in F_g$ be a cyclic word that satisfies the
regular representation criterion
(Proposition~\ref{regular-orbit}) for the mod-$q$
homology cover for even $q\ge 2$. If $w$ is combinatorially rigid,
then $w$ is not virtually geometric.
\end{corollary}

A natural way to construct examples satisfying
Corollary~\ref{CM-NVG} is to start with a word
$w\in F_g$ satisfying the regular representation
criterion and concatenate it with a suitable element
of $[K,K]$, where $K$ is the kernel of the defining
epimorphism $\phi\colon F_g\to G$ of the mod-$q$
homology cover. Indeed, for $w\in K$ and $k\in[K,K]$,
the preferred lifts of $w$ and $wk$ represent the
same homology class and hence generate the same
$\IC[G]$-subrepresentation.

\begin{bsp}\label{ex-ref}
Consider the word $w=a^3b^{-1}ab$ from Section~\ref{ch6.1} and let
$\phi\colon F_2\to(\IZ/2\IZ)^2$ be the defining epimorphism
of the mod-$2$ homology cover $\Gamma_2\to R_2$ with
kernel $K=\ker\phi$.
Observe that, after identifying parallel edges,
$\Wh(w)$ is the complete graph $K_4$ minus the
edge joining $b$ and $b^{-1}$. In order to satisfy $(C)$, it would therefore suffice to introduce the subword $b^2$ while preserving the edges of the Whitehead graph of $w$. Furthermore, $w$ already contains the cyclic subwords
$$aab^{-1},\qquad b^{-1}ab,\qquad baa$$
and hence satisfies $(M)$ with respect to $a$.
To satisfy $(M)$ with respect to $b$, it would suffice
to introduce the subwords
$$bba^{-1},\qquad a^{-1}bb$$
(up to inversion) while preserving the cyclic subword $aba$ of $w$. Observe that the first missing subword $bba^{-1}$ is contained in $b^2a^{-2}$ and that, since $w$ begins with $a$, the second missing subword $a^{-1}bb$ can be introduced (up to inversion) by concatenating $w$ with a word ending in $b^{-2}$. Since $a^2,b^2\in K$, we may thus consider the word
$$w^\dagger=w[a^2,b^2]
=a^3b^{-1}aba^2b^2a^{-2}b^{-2}.$$
Let $z$ and $z^\dagger$ denote the associated edge loops in $R_2$ representing $w$ and $w^\dagger$, respectively. Since $[a^2,b^2]\in[K,K]$, we have
$$[\widetilde{z^\dagger}]=[\widetilde z]\in H_1(\Gamma_2,\IC)$$
and consequently
$$\Span_{\IC[G]}\{[\widetilde{z^\dagger}]\}
=\Span_{\IC[G]}\{[\widetilde z]\}\iso\IC[G],$$
where the last identification was established in Section~\ref{ch6.1}. The word $w^\dagger$ is not a proper power since $b^{-1}ab$ occurs exactly once as a cyclic subword;
together with conditions $(C)$ and $(M)$, this
shows that $w^\dagger$ is combinatorially rigid. By Corollary~\ref{CM-NVG}, $w^\dagger$ is not virtually geometric.\end{bsp}

The examples given so far provide non-virtually geometric words only in rank $g=2$. By Lemma~\ref{induction-lemma}, we know that the
regular representation criterion continues to detect
non-geometricity when passing to free groups of
higher rank. However, viewing such a word $w\in F_2$
as an element of the free factor $F_2$ in
$F_g=F_2*F_{g-2}$ for $g\ge 3$ yields a nontrivial
free splitting of $F_g$ relative to $w$. Although non-virtual geometricity is preserved under such embeddings (compare the proof of \cite[Proposition~4.4]{Manning}), combinatorial rigidity is not. Our final result we stated in the Introduction provides a method to remedy this.\\

The idea is to start with a suitable non-virtually
geometric word $w\in F_k$ and successively increase
the rank of the free group by introducing one
generator at a time. At each step, we concatenate
the resulting word with a word involving the new
generator, chosen so as to ensure combinatorial
rigidity without changing the homology class of
the preferred lift.

Throughout, we identify $F_k$ with a free factor of
$F_g$ via the natural inclusion
$$F\langle a_1,\ldots,a_k\rangle
\le F\langle a_1,\ldots,a_g\rangle$$
for $k\le g$.
Observe that a combinatorially rigid word cannot be
supported on a single generator. We can therefore
always choose a cyclic representative of $w$ whose
initial and terminal letters involve distinct generators.

\begin{manualtheorem}{\ref{final}}
Let $w\in F_k=F\langle a_1,\ldots,a_k\rangle$ for $k\geq 2$
be a combinatorially rigid word that satisfies the regular
representation criterion for the mod-$q$ homology cover
with even $q$. Let $w^\sharp$ be any cyclic representative
of $w$ whose initial and terminal letters involve distinct
generators. Then the cyclic word
$$w_g^\dagger=w^\sharp\prod_{i=k+1}^g
a_i^{-1}[a_i^r,a_{i-1}^s]a_i\in F_g$$
is combinatorially rigid and satisfies the regular representation
criterion for all $g>k$ and all $r,s\in q\IZ_{>0}$.
In particular, $w_g^\dagger$ is not virtually geometric in $F_g$.
\end{manualtheorem}

\begin{proof} We give a proof by induction on $g$.
For each $g>k$, let $G_g=(\IZ/q\IZ)^g$ denote the deck group
of the mod-$q$ homology cover of the $g$-petalled rose $R_g$,
defined by the epimorphism $\phi_g\colon F_g\to G_g$.
Let $K_g=\ker \phi_g$.
Replacing $w$ by its cyclic representative
$w^\sharp$ changes the homology class of its
preferred lift only by a deck transformation.
To keep the notation simple, we may therefore
assume that $w^\sharp=w$.

Recall that by Lemma~\ref{induction-lemma} the homology class of the lift of
$w\in F_k$ already generates the regular representation
of the deck group $G_g$ for every $g>k$, i.e.
$$\Span_{\IC[G_g]}\{[\widetilde w]\}\iso\IC[G_g].$$
Since $K_g$ is normal in $F_g$ and commutator
subgroups are characteristic, $[K_g,K_g]$ is also normal in $F_g$. In particular, since
$a_i^r,a_{i-1}^s\in K_g$ for every $k+1\le i\le g$,
it follows that
$$k_i:=a_i^{-1}[a_i^r,a_{i-1}^s]a_i\in[K_g,K_g].$$
Consequently, the lifts $\widetilde{w_g^\dagger}$
and $\widetilde w$ are homologous for all $g>k$,
and their homology classes generate the same
$\IC[G_g]$-submodule:
$$\Span_{\IC[G_g]}\{[\widetilde{w_g^\dagger}]\}
=\Span_{\IC[G_g]}\{[\widetilde w]\}\iso\IC[G_g].$$
It therefore remains to show that $w_g^\dagger$
is combinatorially rigid. To this end, let us write
$$w=x_1\cdots x_t,\quad
x_i\in\{a_1,\ldots,a_k\}^\pm,\quad x_1\notin\{x_t,x_t^{-1}\}.$$

\noindent
For the base case $g=k+1$, we have
$$w_{k+1}^\dagger
=w a_{k+1}^{-1}[a_{k+1}^r,a_k^s]a_{k+1}.$$
By concatenating $w$ with $k_{k+1}$, we replace
the cyclic subword $x_tx_1$ of $w$ by the sequence
$$x_tk_{k+1}x_1
=x_t(a_{k+1}^{r-1}a_k^sa_{k+1}^{-r}a_k^{-s}a_{k+1})x_1.$$
This corresponds to replacing the edge in $\operatorname{Wh}(w)$
determined by the occurrence of $x_tx_1$ by two new edges
\begin{equation}\label{edges}
x_t\to a_{k+1}^{-1},\qquad a_{k+1}\to x_1^{-1}
\end{equation}
in the new Whitehead graph $\Wh(w_{k+1}^\dagger)$.
We first verify condition $(C)$. Since $r,s\ge 2$,
concatenating $w$ with $k_{k+1}$ introduces a
copy of the complete graph $K_4$ on the vertices
$\{a_k^{\pm1},a_{k+1}^{\pm1}\}$
(see Figure~\ref{basic_append} for an illustration).
We show that removing any two vertices from
$\Wh(w_{k+1}^\dagger)$ leaves it connected.
If at least one of the removed vertices belongs to
$\{a_{k+1},a_{k+1}^{-1}\}$, then at most one vertex
of $\Wh(w)$ is removed. Since $\Wh(w)$ is $3$-connected
by assumption, removing at most one of its vertices
does not disconnect it, even if the edge joining
$x_t$ and $x_1^{-1}$ is also removed. Moreover,
any vertex of $\{a_{k+1},a_{k+1}^{-1}\}$ that has
not been removed is connected to at least one remaining vertex
in $\{a_k,a_k^{-1}\}$.
Otherwise, both removed vertices belong to $\Wh(w)$.
Again, by its $3$-connectivity, removing these two
vertices leaves $\Wh(w)$ connected.
If both $x_t$ and $x_1^{-1}$ remain, the removed edge
is replaced by the edge path
$$x_t\to a_{k+1}^{-1}\to a_{k+1}\to x_1^{-1}.$$
The vertices $a_{k+1},a_{k+1}^{-1}$ are connected
to the remaining vertices of $\Wh(w)$ through
$a_k,a_k^{-1}$, unless both of these vertices are removed.
But since $x_1$ and $x_t$ involve distinct generators,
at least one endpoint of the replaced edge does not
belong to $\{a_k,a_k^{-1}\}$. Thus, even if both
$a_k$ and $a_k^{-1}$ are removed, one of the two edges
in \eqref{edges} still connects the new vertices to
the remaining vertices of $\Wh(w)$.
Hence, removing any two vertices leaves
$\Wh(w_{k+1}^\dagger)$ connected, showing $(C)$.

\begin{figure}[H]
\centering
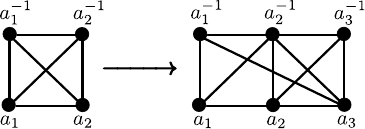
\caption{Illustrating the case $k=r=s=2$ when $x_1=a_1$
and $x_t=a_2$. The graph on the right is a spanning
subgraph of $\operatorname{Wh}(w_3^\dagger)$ and is obtained from the graph on the left by removing the edge joining
$x_t$ and $x_1^{-1}$, adjoining a copy of $K_4$ on
$\{a_2^{\pm1},a_3^{\pm1}\}$, and adding the edges
joining $x_t$ to $a_3^{-1}$ and $a_3$ to $x_1^{-1}$.
Parallel edges are omitted for simplicity.}
\label{basic_append}
\end{figure}

We now verify condition $(M)$ for $w_{k+1}^\dagger$.
The only cyclic $3$-letter subwords of $w$ affected
by the concatenation are $x_{t-1}x_tx_1$ and
$x_tx_1x_2$, which are replaced by
$x_{t-1}x_ta_{k+1}$ and $a_{k+1}x_1x_2$,
respectively.
Since $x_1$ and $x_t$ involve distinct generators,
at most one of the three subwords witnessing
$(M)$ for each $a_i$, $1\leq i\leq k$, is affected.
Replacing the corresponding adjacent letter by
$a_{k+1}^{\pm1}$ preserves the pairwise distinctness
required in $(M)$.
Hence it suffices to verify $(M)$ for $a_{k+1}$.
To this end, we find the following $3$-letter subwords
of $w_{k+1}^\dagger$, up to inversion:
$$a_{k+1}a_{k+1}a_k^{-1},\qquad
a_ka_{k+1}a_{k+1},\qquad
a_k^{-1}a_{k+1}x_1.$$
If $x_1\notin\{a_k,a_k^{-1}\}$, these subwords already
satisfy the pairwise distinctness required in $(M)$.
Otherwise, since $x_1$ and $x_t$ involve distinct
generators, we have $x_t\notin\{a_k,a_k^{-1}\}$.
For $r=2$, we therefore choose the subwords
$$x_ta_{k+1}a_k,\qquad
a_{k+1}a_{k+1}a_k^{-1},\qquad
a_ka_{k+1}a_{k+1}.$$
For $r>2$, on the other hand, both
$a_{k+1}a_{k+1}a_k$ and $a_{k+1}a_{k+1}a_k^{-1}$
occur as subwords up to inversion.
Hence we may choose
$$a_{k+1}a_{k+1}a_k^\varepsilon,\qquad
a_ka_{k+1}a_{k+1},\qquad
a_k^{-1}a_{k+1}x_1,$$
where $\varepsilon\in\{\pm1\}$ is chosen so that
$a_k^\varepsilon\not=x_1$.
Thus, $(M)$ is satisfied for all generators
$a_1,\ldots,a_{k+1}$.
Furthermore, since $a_{k+1}^{-r}$ occurs exactly
once as a cyclic subword of $w_{k+1}^\dagger$,
the latter is not a proper power.
Hence $w_{k+1}^\dagger$ is combinatorially rigid.\\

For $g\ge k+1$, suppose now that $w_g^\dagger$ is
combinatorially rigid and let
$$w_{g+1}^\dagger=w_g^\dagger k_{g+1}
=w_g^\dagger(a_{g+1}^{-1}[a_{g+1}^r,a_g^s]a_{g+1}).$$
Since $w_g^\dagger$ begins with $x_1$ and ends with
$a_g$, its initial and terminal letters involve
distinct generators. Thus, by the same argument
as in the base case, $w_{g+1}^\dagger$ satisfies
conditions $(C)$ and $(M)$.
Furthermore, the subword $a_{g+1}^{-r}$ occurs
exactly once in $w_{g+1}^\dagger$, so the latter
is not a proper power.
Hence $w_{g+1}^\dagger$ is combinatorially rigid,
which finishes the proof of the first assertion. The second assertion then follows from
Corollary~\ref{CM-NVG}. \end{proof}

\noindent\textbf{AI declaration.}
An LLM (ChatGPT 5.6 Sol) was used for literature searches
and for an adversarial reading of the final manuscript.
It drew attention to the need to
address the non-orientable case, as discussed
in Section~\ref{non-orientable}. The proofs and mathematical arguments presented in this paper were independently developed by the author.

\bibliographystyle{amsalpha}
\bibliography{sample}

\end{document}